\documentclass[a4paper,reqno]{amsart}

\usepackage[utf8]{inputenc}
\usepackage{dsfont}
\usepackage[all]{xy}
\usepackage{mathrsfs}
\usepackage[hidelinks]{hyperref}
\usepackage[all]{xy}
\usepackage{amssymb}
\usepackage[a4paper]{geometry}
\usepackage{caption}
\usepackage{subcaption}
\usepackage[backend=biber,style=alphabetic,sorting=nyvt]{biblatex}
\usepackage{graphicx}
\usepackage{enumitem,nicefrac}
\usepackage{esint}
\usepackage{xcolor}
\usepackage{float}
\usepackage[foot]{amsaddr}

\DeclareNolabel{
  \nolabel{\regexp{[\p{Z}\p{P}\p{S}\p{C}]+}}
}

\newcommand*{\Id}{\textup{Id}}
\renewcommand*{\d}{\textup{d}}

\newcommand*{\sign}{\textup{sign}}

\newcommand*{\WP}{\textup{WP}}
\newcommand*{\PSL}{\textup{PSL}}

\newcommand*{\norm}{||~.~||}

\makeatletter
	\newcommand{\vanishspace}{
		\@ifnextchar({}{
			\@ifnextchar[{}{
				\thinspace
			}	
		}
	}
\makeatother

\renewcommand{\bar}[1]{\overline{#1}}

\renewcommand{\Re}[1]{\textup{Re}\vanishspace #1}
\renewcommand{\Im}[1]{\textup{Im}\vanishspace #1}

\theoremstyle{plain}
    \newtheorem{Theo}{Theorem}[section]
    \newtheorem{Cor}[Theo]{Corollary}
    \newtheorem{Lem}[Theo]{Lemma}
    \newtheorem{Prop}[Theo]{Proposition}
\theoremstyle{definition}
    \newtheorem{Def}[Theo]{Definition}
\theoremstyle{remark}
    \newtheorem*{Rem}{Remark}
    \newtheorem*{Rems}{Remarks}
    \newtheorem*{Ex}{Example}

\title{The Weil-Petersson Riemannian pairing in Fenchel-Nielsen coordinates}

\author{Victor Le Guilloux\textsuperscript{1}}
\address[1]{IMJ-PRG site Sophie Germain, 8 Place Aurélie Nemours, 75013 Paris}
\email{victor.le-guilloux@u-pariscite.fr}


\begin{document}

\maketitle

\begin{abstract}
	In this article we compute an expression of the Fenchel-Nielsen twist $\tau_\alpha$ along a simple closed curve $\alpha$ on a hyperbolic surface in terms of cross ratios and solutions of the Beltrami equation. We then deduce the expression of the infinitesimal length deformation $\frac{\partial}{\partial\ell_\alpha}$ by two different means, one them yielding a new proof of Wolpert's formula for the imaginary part of the Weil-Petersson metric on the Teichmüller space $\mathcal{T}_g$. We finally use our formula for the twist $\tau_\alpha$ to compute the coefficients of the Weil-Petersson Riemannian metric in Fenchel-Nielsen coordinates which in turn gives the exression of the almost complex structure of $\mathcal{T}_g$ in Fenchel-Nielsen coordinates.
\end{abstract}

\tableofcontents

\section{Introduction}

\subsection{Main results}

The \emph{Teichmüller space} $\mathcal{T}_g$ is the space of isotopy classes of closed Riemmann surfaces of genus $g$. On the one hand, by considering the Teichmüller space as the set of quasiconformal deformations of Riemann surfaces, we can equip $\mathcal{T}_g$ with a complex structure and a Kähler metric $h_\WP$ called the \emph{Weil-Petersson metric}. On the other hand, we can use Riemann's uniformization theorem to define real coordinates on $\mathcal{T}_g$ corresponding to geometric quantities measured on closed hyperbolic surfaces of genus $g$. These coordinates are called \emph{Fenchel-Nielsen coordinates} and are defined the following way: consider a \emph{pants decompostion} $\mathscr{P}$, i.e. a maximal set of simple disjoint geodesics, and for each $\alpha\in\mathscr{P}$, we measure its length $\ell_\alpha$ as well as a gluing parameter $\tau_\alpha$ along $\alpha$, called the \emph{twist}. The parameters $(\ell_\alpha,\tau_\alpha)_{\alpha\in\mathscr{P}}$ are global coordinates on $\mathcal{T}_g$ inducing a homeomorphism $\mathcal{T}_g\cong(\mathbf{R}_{>0}\times\mathbf{R})^{3g-3}$. Our main results are the following: in Section \ref{S2}, given a curve $\alpha$, we first provide an expression of $\tau_\alpha$ in terms of cross ratios of real numbers, which enables us to compute an expression for the vector field $\frac{\partial}{\partial\ell_\alpha}=i\nabla\tau_\alpha$ by two different ways (one of them yielding a new proof of Wolpert's magic formula for $\omega_\WP=2\Im h_\WP$ in Section \ref{S3}). We then prove in Section \ref{S4}:

\begin{Theo}
	Let $\mathscr{P}$ be a pants decomposition and $\alpha,\beta\in\mathscr{P}$. We measure the twist $\tau_\alpha$ as the oriented length of the geodesic arc of $\alpha$ between the common perpendiculars between $\alpha$ and $\beta_1$ and between $\alpha$ and $\beta_2$, where $\beta_1,\beta_2\in\mathscr{P}$ and $\beta_1$ is to the left of $\alpha$ and $\beta_2$ to the right. Let $g_\WP=2\Re h_\WP$. Given $\varepsilon,\varepsilon'\in\{-1,1\}$ and $i\in\{1,2\}$, denote by $\sigma(\beta_i^{\varepsilon'},\alpha^\varepsilon)$ the non closed simple geodesic arc which asymptotically winds around $\beta_i^{\varepsilon'}$ at time $-\infty$ and around $\alpha^\varepsilon$ at time $+\infty$. We have:
	\[
		g_\WP(\nabla\tau_\alpha,\nabla\ell_\beta) = \delta_{\alpha\beta}\frac{\tau_\alpha}{2\pi}-\frac{1}{4\pi}\sum_{\varepsilon,\varepsilon'}\varepsilon\bigg(\sum_{c_1}R(\cosh\ell_{c_1})-\sum_{c_2}R(\cosh\ell_{c_2})\bigg),
	\]
	where $\delta_{\alpha\beta}$ is the Kronecker symbol, $R(u)=u\log|\frac{u+1}{u-1}|-2$ and the sums range over $\varepsilon,\varepsilon'\in\{-1,1\}$ and $c_i$ in the set of common perpendicular geodesic arcs between $\beta$ and $\sigma(\beta_i^{\varepsilon'},\alpha^\varepsilon)$.
\end{Theo}

We also compute the pairings $g_\WP(\nabla\tau_\alpha,\nabla\tau_{\alpha'})$ for $\alpha,\alpha'\in\mathscr{P}$.

\begin{Theo}
	Let $\alpha,\alpha'\in\mathscr{P}$, we measure the twists $\tau_\alpha$ (resp. $\tau_{\alpha'}$) using the common perpendiculars between $\alpha$ and $\beta_1,\beta_2\in\mathscr{P}$ (resp. between $\alpha'$ and $\beta_1',\beta_2'$) with $\beta_1$ to the left of $\alpha$ (resp. $\beta_1'$ to the left of $\alpha'$) and $\beta_2$ to the right (resp. $\beta_2'$ to the right). We have:
	\[
		g_\WP(\nabla\tau_\alpha,\nabla\tau_{\alpha'}) = \frac{1}{16\pi}\big(L(\alpha,\alpha')+A(\alpha,\alpha')+Q(\alpha,\alpha')\big),
	\]
	where
	\begin{align*}
		L(\alpha,\alpha') = & \sum_{\varepsilon,\varepsilon',\varepsilon_1,\varepsilon_2}\varepsilon\varepsilon'\bigg(\sum_{c_{11}}R(\cosh\ell_{c_{11}}) + \sum_{c_{22}}R(\cosh\ell_{c_{22}}) - \sum_{c_{12}}R(\cosh(\ell_{c_{12}}) - \sum_{c_{21}}R(\cosh\ell_{c_{21}})\bigg) \\
		A(\alpha,\alpha') = & \sum_{\varepsilon,\varepsilon',\varepsilon_1,\varepsilon_2}\varepsilon\varepsilon'\bigg(\sum_{\theta_{11}}R(\cos\theta_{11}) + \sum_{\theta_{22}}R(\cos\theta_{22}) - \sum_{\theta_{12}}R(\cos\theta_{12}) - \sum_{\theta_{21}}R(\cos\theta_{21})\bigg),
	\end{align*}
	and the sums range over $\varepsilon,\varepsilon',\varepsilon_1,\varepsilon_2\in\{-1,1\}$ and over $c_{ij}$ in the set of common perpendicular geodesic arcs between $\sigma(\beta_i^{\varepsilon_1},\alpha^\varepsilon)$ and $\sigma(\beta_j^{\prime\varepsilon_2},\alpha^{\prime\varepsilon'})$ and $\theta_{ij}$ in the set of angles at the intersections between $\sigma(\beta_i^{\varepsilon_1},\alpha^\varepsilon)$ and $\sigma(\beta_j^{\prime\varepsilon_2},\alpha^{\prime\varepsilon'})$ for $i,j\in\{1,2\}$. The term $Q(\alpha,\alpha')$ depends on the relative positions of the curves $\alpha,\alpha',\beta_1,\beta_2,\beta_1',\beta_2'$.
\end{Theo}

This, together with computations of Riera from \cite{Rie05}, enables us to compute the expression in Fenchel-Nielsen coordinates of the almost complex structure $J\colon x\in T\mathcal{T}_g\longmapsto ix$.

\begin{Theo}
	Let $\mathscr{P}$ be a pants decomposition of $S_0$. For each $\alpha\in\mathscr{P}$, denote by $\beta_1(\alpha)$ and $\beta_2(\alpha)$ the curves in $\mathscr{P}$ used to determine the twist $\tau_\alpha$, with $\beta_1(\alpha)$ to the left of $\alpha$ and $\beta_2(\alpha)$ to the right.
	\begin{align*}
		J\Big(\frac{\partial}{\partial\tau_\alpha}\Big) = -\frac{2\ell_\alpha}{\pi}\frac{\partial}{\partial\ell_\alpha}-\frac{\tau_\alpha}{2\pi}\frac{\partial}{\partial\tau_\alpha} - \frac{1}{4\pi}\sum_{\beta\in\mathscr{P}}\bigg[ & 8\bigg(\sum_c R(\cosh\ell_c)\bigg)\frac{\partial}{\partial\ell_\beta} \\
		& -\bigg(\sum_{\varepsilon,\varepsilon'}\varepsilon\bigg(\sum_{c_1}R(\cosh\ell_{c_1})-\sum_{c_2}R(\cosh\ell_{c_2})\bigg)\bigg)\frac{\partial}{\partial\tau_\beta}\bigg],
	\end{align*}
	where the sums range over $c$ in the set of common perpendicular geodesic arcs between $\alpha$ and $\beta$, $\varepsilon,\varepsilon'\in\{-1,1\}$ and $c_i$ in the set of common perpendiculars between $\alpha$ and $\sigma(\beta^\varepsilon,\beta_i(\beta)^{\varepsilon'}))$.
	
	We also have:
	\begin{align*}
		J\Big(\frac{\partial}{\partial\ell_\alpha}\Big) = \frac{\tau_\alpha}{2\pi}\frac{\partial}{\partial\ell_\alpha} + \frac{1}{16\pi}\sum_{\beta\in\mathscr{P}}\bigg[ & \big(L(\alpha,\beta)+A(\alpha,\beta)+Q(\alpha,\beta)\big)\frac{\partial}{\partial\tau_\beta} \\
		& -4\bigg(\sum_{\varepsilon,\varepsilon'}\varepsilon\bigg(\sum_{c_1}R(\cosh\ell_{c_1})-\sum_{c_2}R(\cosh\ell_{c_2})\bigg)\bigg)\frac{\partial}{\partial\ell_\beta}\bigg].
	\end{align*}
\end{Theo}

\subsection{The Teichmüller space of a Riemann surface}

Let $S_0$ be a closed orientable surface of genus $g\geq2$ and let us fix a Riemann surface structure on $S_0$. The \emph{Teichmüller space of $S_0$} is the set $\mathcal{T}_g$ of equivalence classes of \emph{marked Riemann surfaces homeomorphic to $S_0$}, i.e. of pairs $(X,f)$ made of a Riemann surface $X$ and a quasiconformal homeomorphism $f\colon S_0\longrightarrow X$, where two such pairs $(X_1,f_1)$ and $(X_2,f_2)$ are equivalent if there exists a conformal mapping $h\colon X_1\longrightarrow X_2$ such that $f_2\circ h\circ f_1^{-1}$ is isotopic to $\Id_{S_0}$. As a consequence of the Riemann uniformization theorem, it is equivalent to define $\mathcal{T}_g$ as the set of equivalence classes of \emph{marked hyperbolic surfaces}\footnote{A \emph{marked hyperbolic surface} is defined similarly as a pair $(X,f)$ made of a hyperbolic surface $X$ and an orientation preserving homeomorphism $f\colon S_0\longrightarrow X$, and two marked hyperbolic surfaces are identified using orientation preserving isometries instead of conformal mappings.}. Any set of \emph{Fenchel-Nielsen coordinates} provides a homeomorphism $\mathcal{T}_g\cong\mathbf{R}_{>0}^{3g-3}\times\mathbf{R}^{3g-3}$. We construct these coordinates the following way.

Fix a \emph{pants decomposition $\mathscr{P}$} of $S_0$, i.e. a family of disjoint, non-contractible and pairwise non-homotopic simple curves on $S_0$. For each $\alpha\in\mathscr{P}$ and $[X,f]\in\mathcal{T}_g$ (seen as the class of a marked hyperbolic surface), we denote by $\ell_\alpha([X,f])$ the length of the unique geodesic of $X$ homotopic to $f(\alpha)$.

The complement $S_0\backslash\mathscr{P}$ is a disjoint union of $2g-2$ surfaces homeomorphic to three-holed spheres, called \emph{pairs of pants}. Any pair of pants can be equipped with a hyperbolic metric with geodesic boundaries, and this metric is uniquely determined up to isometry by the lengths of the geodesic boundaries. The hyperbolic metric of a marked hyperbolic surface $(X,f)$ inside each connected component of $X\backslash f(\mathscr{P})$ is therefore uniquely determined by the length parameters\footnote{Composing $f$ with an isotopy, we can assume without loss of generality that $f(\mathscr{P})$ is a union of geodesics of $X$, the surface $X\backslash f(\mathscr{P})$ is therefore a disjoint union of hyperbolic pairs of pants with geodesic boundaries.} $\ell_\alpha([X,f])$ for $\alpha\in\mathscr{P}$. To fully recover the hyperbolic metric of $[X,f]$, one needs to consider a \emph{twist parameter} $\tau_\alpha([X,f])$ defined along each $\alpha\in\mathscr{P}$ by considering the oriented length of the geodesic arc of $f(\alpha)$ between the common perpendiculars between $f(\alpha)$ and neighboring geodesics of $f(\mathscr{P})$. In order to distinguish two marked hyperbolic surfaces obtained from each other by performing Dehn twists along curves of $\mathscr{P}$, the twist parameters $\tau_\alpha$ take values in $\mathbf{R}$. The family $(\ell_\alpha,\tau_\alpha)_{\alpha\in\mathscr{P}}$ is called a \emph{set of Fenchel-Nielsen coordinates}, and defines a homeomorphism $\mathcal{T}_g\longrightarrow\mathbf{R}_{>0}^{3g-3}\times\mathbf{R}^{3g-3}$.

This homeomorphism does not depend on the choice of the Riemann surface structure we fixed on $S_0$.

\subsection{Quasiconformal deformation and Beltrami differentials}

Equipping $S_0$ with a Riemannian surface structure enables us to write it as a quotient $\mathbf{H}/\Gamma_0$ of the upper half-plane, where $\Gamma_0\subset\PSL_2(\mathbf{R})$ is a Fuchsian group. The marked hyperbolic surface $[S_0,\Id_{S_0}]$ will be called the \emph{base point}.

A \emph{Beltrami differential with respect to $\Gamma_0$} is an element $\mu\in L^\infty(\mathbf{H})$ such that:
\[
	\forall\gamma\in\Gamma_0,\mu\circ\gamma\cdot\frac{\bar{\gamma'}}{\gamma'}=\mu.
\]
We denote by $B(\Gamma_0)$ the set of Beltrami differentials with respect to $\Gamma_0$ and by $B_1(\Gamma_0)$ the open unit ball of $B(\Gamma_0)$ (for $\norm_\infty$). The elements of $B_1(\Gamma_0)$ are called the \emph{Beltrami coefficients with respect to $\Gamma_0$}.

Given $\mu\in B_1(\Gamma_0)$, we let:
\[
	(B^\mu)\colon\left\{\begin{array}{lll}
		\dfrac{\partial f}{\partial\bar{z}}(z) & = \mu(z)\dfrac{\partial f}{\partial z}(z) & \textup{ if } z \in\mathbf{H} \\[8pt]
		\dfrac{\partial f}{\partial\bar{z}}(z) & = \bar{\mu}(\bar{z})\dfrac{\partial f}{\partial z}(z) & \textup{ if } z\in\mathbf{H}^*
	\end{array}\right.,
\]
where $\mathbf{H}^*$ is the lower half-plane. This equation admits a unique quasiconformal solution $f^\mu$ fixing 0, 1 and $\infty$. The solution $f^\mu$ preserves (setwise) $\mathbf{H}$, the group $\Gamma^\mu=f^\mu\Gamma_0 f^{\mu-1}$ is Fuchsian and the surface $X^\mu=\mathbf{H}/\Gamma^\mu$ is therefore a Riemann surface and $f^\mu$ induces a quasiconformal homeomorphism $\bar{f^\mu}\colon S_0\longrightarrow X^\mu$. Any point of $\mathcal{T}_g$ can be obtained as some $[X^\mu,\bar{f^\mu}]$, and we have $[X^\mu,\bar{f^\mu}]=[X^\nu,\bar{f^\nu}]$ if and only if $f^\mu\equiv f^\nu$ on $\bar{\mathbf{R}}=\mathbf{R}\cup\{\infty\}$, in which case we denote $\mu\sim\nu$. Hence we have an identification $\mathcal{T}_g\cong B_1(\Gamma_0)/\sim$.

Solutions of $(B^\mu)$ provide a convenient tool to translate deformations of hyperbolic surfaces in terms of Beltrami coefficients. Using \emph{Bers' embedding} we can identify $B_1(\Gamma_0)/\sim$ with an open set of the space of \emph{harmonic Beltrami differentials $HB(\Gamma_0)$}, which makes $\mathcal{T}_g$ a complex manifold of dimension $3g-3$ according to the Riemann-Roch theorem. We therefore identify the tangent space of $\mathcal{T}_g$ at the base point $[S_0,\Id_{S_0}]$ with $HB(\Gamma_0)$. More generally, for any $\mu\in B_1(\Gamma_0)$ the tangent space of $\mathcal{T}_g$ at $[X^\mu,\bar{f^\mu}]$ is identified with $HB(\Gamma^\mu)$.

\subsection{The Weil-Petersson Kähler metric}

Using the identification of the tangent bundle of $\mathcal{T}_g$ with spaces of harmonic Beltrami differentials, one can equip the Teichmüller space with the \emph{Weil-Petersson metric $h_\WP$}. Given $\lambda\in B_1(\Gamma_0)$ and $\mu,\nu\in HB(\Gamma^\lambda)$, we have:
\[
	h_\WP(\mu,\nu)=\iint_{X^\lambda}\mu\bar{\nu}\d\sigma^\lambda,
\]
where $\d\sigma^\lambda$ is the hyperbolic area element of $X^\lambda$. We denote $g_\WP=2\Re h_\WP$ and $\omega_\WP=2\Im h_\WP$. The Weil-Petersson Hermitian structure of $\mathcal{T}_g$ does not depend neither on the choice of the Riemann surface structure we equipped $S_0$ with nor on any choice of a pants decomposition of $S_0$. Ahlfors proved in \cite{Ahl61} that $h_\WP$ is Kähler, i.e. $\omega_\WP$ is symplectic. Wolpert computed the expression of $\omega_\WP$ in any set of Fenchel-Nielsen coordinates.

\begin{Theo}[Wolpert's magic formula, \cite{Wol85}]
	Let $\mathscr{P}$ be a pants decomposition of $S_0$. We have:
	\[
		\omega_\WP=\sum_{\alpha\in\mathscr{P}}\d\ell_\alpha\wedge\d\tau_\alpha.
	\]
\end{Theo}

We will give a new proof of this result in Section \ref{S3} relying on our computations of Paragraphs \ref{S2:Subsec:Twist} and \ref{S2:Subsec:Hamilton}.

\subsection{The Weil-Petersson Riemannian metric and the almost complex structure of the Teichmüller space}

Given two geodesics $\alpha,\beta$ on $S_0$, Riera computed in \cite{Rie05} the Weil-Petersson Riemannian pairing of the gradients $\nabla\ell_\alpha,\nabla\ell_\beta$. Denote by $C(\alpha,\beta)$ the set of common perpendicular geodesic arcs between $\alpha$ and $\beta$. Let:
\begin{equation}\label{S1:Eq:DefFuncR}
	R\colon u\mapsto u\log\Big|\frac{u+1}{u-1}\Big|-2.
\end{equation}

\begin{Theo}[Length-length gradient paring, \cite{Rie05}]
	Let $\alpha$ and $\beta$ be two closed geodesics on $S_0$. We have:
	\[
		g_\WP(\nabla\ell_\alpha,\nabla\ell_\beta) = \delta_{\alpha\beta}\frac{2\ell_\alpha}{\pi} + \frac{2}{\pi}\sum_{c\in C(\alpha,\beta)}R(\cosh\ell_c).
	\]
\end{Theo}

Wolpert computed estimates on the pairing $g_\WP(\nabla\ell_\alpha,\nabla\ell_\beta)$ in the regime of small lengths $\ell_\alpha$ and $\ell_\beta$ in \cite{Wol08} and proved that $g_\WP(\nabla\ell_\alpha,\nabla\ell_\beta)=\frac{2}{\pi}\delta_{\alpha\beta}\ell_\alpha+O(\ell_\alpha^2\ell_\beta^2)$. He also computed estimates on the real and complex Hessians of $\ell_\alpha$.

If $\alpha$ is a simple closed geodesic, we additionnally have $\nabla\ell_\alpha=i\frac{\partial}{\partial\tau_\alpha}$, hence this formula for the Riemannian pairing of length gradients gives some of the coefficients of the Weil-Petersson Riemannian metric in Fenchel-Nielsen coordinates.

Let $J\colon x\in T\mathcal{T}_g\longmapsto ix$ be the almost complex structure of the Teichmüller space. Since we have:
\begin{equation}\label{S1:Eq:CompTriple}
	\forall x,y\in T\mathcal{T}_g, g_\WP(x,y) = \omega_\WP(x,iy),
\end{equation}
it is sufficient to compute the expression in Fenchel-Nielsen coordinates of two of the $g_\WP$, $\omega_\WP$, $J$, to calculate the third one. Hence we can use Wolpert's magic formula together with Riera's formula for the pairing $g_\WP(\frac{\partial}{\partial\tau_\alpha},\frac{\partial}{\partial\tau_\beta})$ to compute a part of the almost complex structure $J$ in Fenchel-Nielsen coordinates. Riera also computed in \cite{Rie15} the almost complex structure of the Teichmüller space in local coordinates.

We use in Section \ref{S4} our computations of Paragraphs \ref{S2:Subsec:Twist} and \ref{S2:Subsec:Hamilton} to compute the remaining coefficients $g_\WP(\frac{\partial}{\partial\tau_\alpha},\frac{\partial}{\partial\ell_\beta})$ and $g_\WP(\frac{\partial}{\partial\ell_\alpha},\frac{\partial}{\partial\ell_\beta})$. This enables us to obtain an explicit description of $J$ in Fenchel-Nielsen coordinates.

\subsection{Aknoledgements}

I would like to thank Scott Wolpert for taking the time to answer my questions.

This research has been partially funded by the European Research Council (ERC) under the European Union's Horizon 2020 research and innoviation programme (Grant agreements No. 101096550 InSpeGMoS and No. 101141508 UniGeoDyM).

\section{Measuring hyperbolic geometric quantities using the cross ratio}\label{S2}

\subsection{Measuring the length of a geodesic}

Let us recall the definition of the cross ratio of four real numbers. Given $a,b,c,d\in\bar{\mathbf{R}}$ distinct real numbers, their \emph{cross-ratio} is defined as:
\[
	[a:b:c:d] = \frac{(a-c)(b-d)}{(a-d)(b-c)}.
\]
A first example of a hyperbolic geometric quantity measured using a cross ratio is provided by Wolpert in \cite{Wol83} by the measure of the length of a geodesic. Given a geodesic $\alpha$ on $S_0$, we lift $\alpha$ to a geodesic axis of $\mathbf{H}$ with end points $a,r\in\bar{\mathbf{R}}$. Let $A\in\Gamma_0$ be the hyperbolic translation with attractive and repelling fixed points $a$ and $r$ respectively and length $\ell_\alpha(S_0)$. For any $t\in\bar{\mathbf{R}}\backslash\{a,r\}$, we have:
\[
	\ell_\alpha(S_0) = [r:a:At:t].
\]
Gardiner computed in \cite{Gar75} the symplectic gradient (with respect to the Weil-Petersson symplectic structure) of the length function $\ell_\alpha\colon\mathcal{T}_g\longrightarrow\mathbf{R}$. Let:
\[
	\omega_\alpha\colon z\longmapsto\frac{(r-a)^2}{(z-r)^2(z-a)^2}.
\]
The \emph{Petersson series of $\omega_\alpha$} is defined as:
\[
	\theta\omega_\alpha = \sum_{\gamma\in\langle A\rangle\backslash\Gamma_0}\omega_\alpha\circ\gamma\cdot(\gamma')^2.
\]
We then have:
\[
	\frac{\partial}{\partial\tau_\alpha} = -\frac{i}{\pi}\lambda_\mathbf{H}^{-2}\bar{\theta\omega_\alpha},
\]
where $\lambda_\mathbf{H}(z)=\Im(z)^{-1}$, and:
\begin{equation}\label{S2:Eq:GardinerInfTwist}
	\d\ell_\alpha = -\omega_\WP\Big(\frac{\partial}{\partial\tau_\alpha},~.~\Big).
\end{equation}
Hejhal gave another expression of the Petersson series $\theta\omega_\alpha$ defining the infinitesimal twist $\frac{\partial}{\partial\tau_\alpha}$ in \cite{Hej78}. We will recall this expression later to illustrate the Hamiltonian properties of functions defined on $\mathcal{T}_g$ using cross ratios (see (\ref{S2:Eq:HejhalInfTwist})).

\begin{Rems}
	\begin{itemize}[label=$\bullet$]
	\item We can also deduce from (\ref{S2:Eq:GardinerInfTwist}) that:
	\[
		\nabla\ell_\alpha = i\frac{\partial}{\partial\tau_\alpha}.
	\]
	\item Another example of a geometric quantity measured using cross ratios is the distance between two geodesics of $\mathbf{H}$. Indeed, given two geodesics $(a,b)$ and $(p,q)$ of $\mathbf{H}$, when denoting by $\delta$ the hyperbolic distance between these axes, we have:
\begin{equation}\label{S2:Eq:CRDist}
	\pm\cosh\delta=2[p:a:b:q]-1.
\end{equation}
However if $(a,b)$ and $(p,q)$ intersect with angle $\theta$, we have:
\[
	\pm\cos\theta=2[p:a:b:q]-1.
\]
	\end{itemize}
	The $\pm$ sign in (\ref{S2:Eq:CRDist}) is determined the following way: if $(a,b)$ and $(p,q)$ are oriented from $a$ to $b$ and from $p$ to $q$ respectively, $\pm=+$ if $(p,q)$ is to the left of $(a,b)$ and $(a,b)$ is to the right of $(p,q)$ (or conversely), and $\pm=-$ if $(a,b)$ and $(p,q)$ are both to the left (of both to the right) of each other.
\end{Rems}

\subsection{Measuring the twist along a simple closed geodesic}\label{S2:Subsec:Twist}

Another example of a geometric quantity measured using cross ratios given by Wolpert in \cite{Wol83} is the twist parameter $\tau_\alpha$ defined along a simple curve $\alpha$. We propose here an explicit formula for the twist.

Let $\mathscr{P}$ be a pants decomposition of $S_0$ and $\alpha,\beta_1,\beta_2\in\mathscr{P}$ be such that the twist parameter $\tau_\alpha$ is measured as the oriented distance between the common perpendiculars joining $\alpha$ and $\beta_1$ and joining $\alpha$ and $\beta_2$. Let us first assume that we lift $\alpha$ to the axis $(0,\infty)$, $\beta_1$ to the axis $(a,b)$ for some $a,b<0$ and $\beta_2$ to the axis $(1,d)$ for some $d>0$, such that the common perpendiculars between $(0,\infty)$ and $(a,b),(1,d)$ are lifts of the common perpendiculars used to define the twist $\tau_\alpha$. From now on we will always lift geodesics of $S_0$ this way.

The common perpendicular between the axes $(0,\infty)$ and $(a,b)$ is given by an arc of the circle of center 0 and radius $\sqrt{ab}$, and the common perpendicular between $(0,\infty)$ and $(1,d)$ is an arc of circle of center 0 and radius $\sqrt{d}$.

\begin{figure}[H]
    \centering
    \includegraphics[page=3]{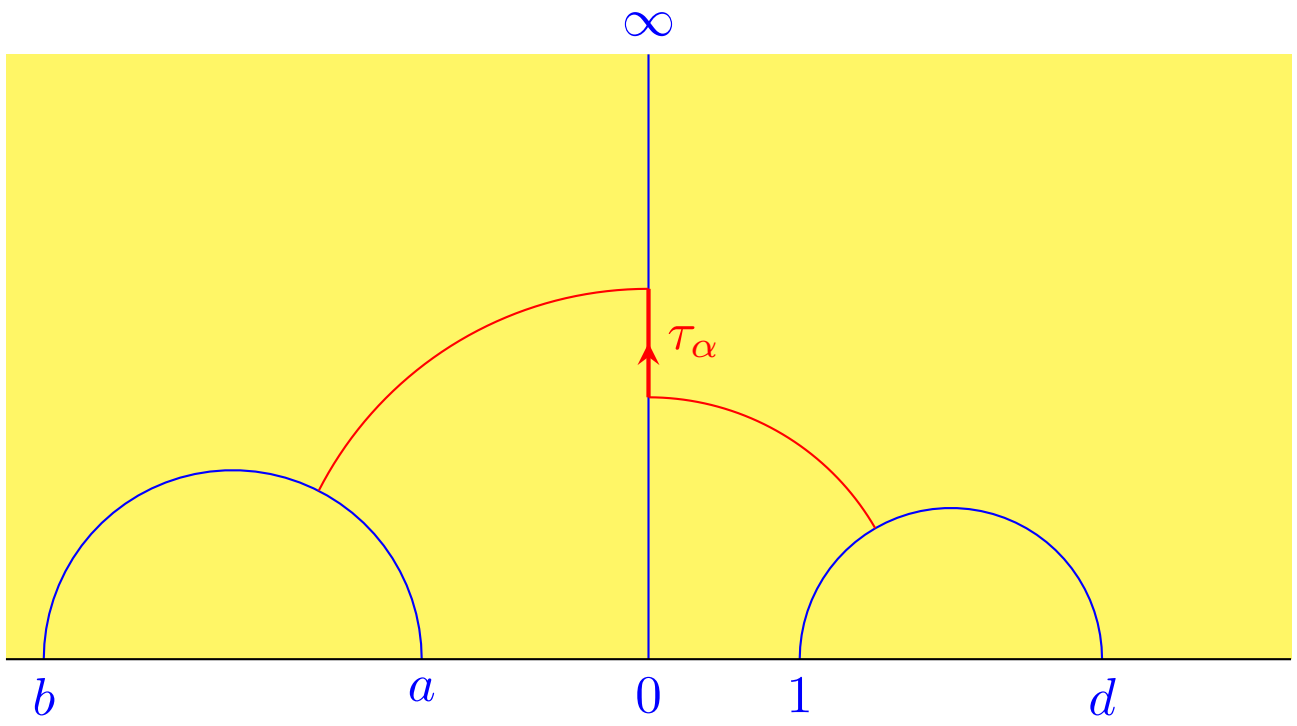}
    \caption{The twist along the curve $\alpha$.}
\end{figure}

Let $\mu\in B_1(\Gamma_0)$. The equivalence class of the marked hyperbolic surface $(X^\mu,\bar{f^\mu})$ is uniquely determined by the action of $f^\mu$ on $\bar{\mathbf{R}}$, hence we have:
\[
	\tau_\alpha([X^\mu,\bar{f^\mu}]) = \frac{1}{2}\log\bigg(\frac{f^\mu(a)f^\mu(b)}{f^\mu(d)}\bigg) = \frac{1}{2}\log\Big([0:\infty:f^\mu(a):1]\times[0:\infty:f^\mu(b):f^\mu(d)]\Big).
\]
In general, if we lift $\alpha$ to a general axis $(t,u)$ and $\beta_2$ to $(c,d)$, we have the following:

\begin{Lem}\label{S2:Lem:TwistCR}
	With the same notations as above, we have:
	\[
		\tau_\alpha([X^\mu,\bar{f^\mu}])=\frac{1}{2}\log\Big([f^\mu(t):f^\mu(u):f^\mu(a):f^\mu(c)]\times[f^\mu(t):f^\mu(u):f^\mu(b):f^\mu(d)]\Big).
	\]
\end{Lem}

\begin{figure}[H]
	\centering
	\includegraphics[page=5]{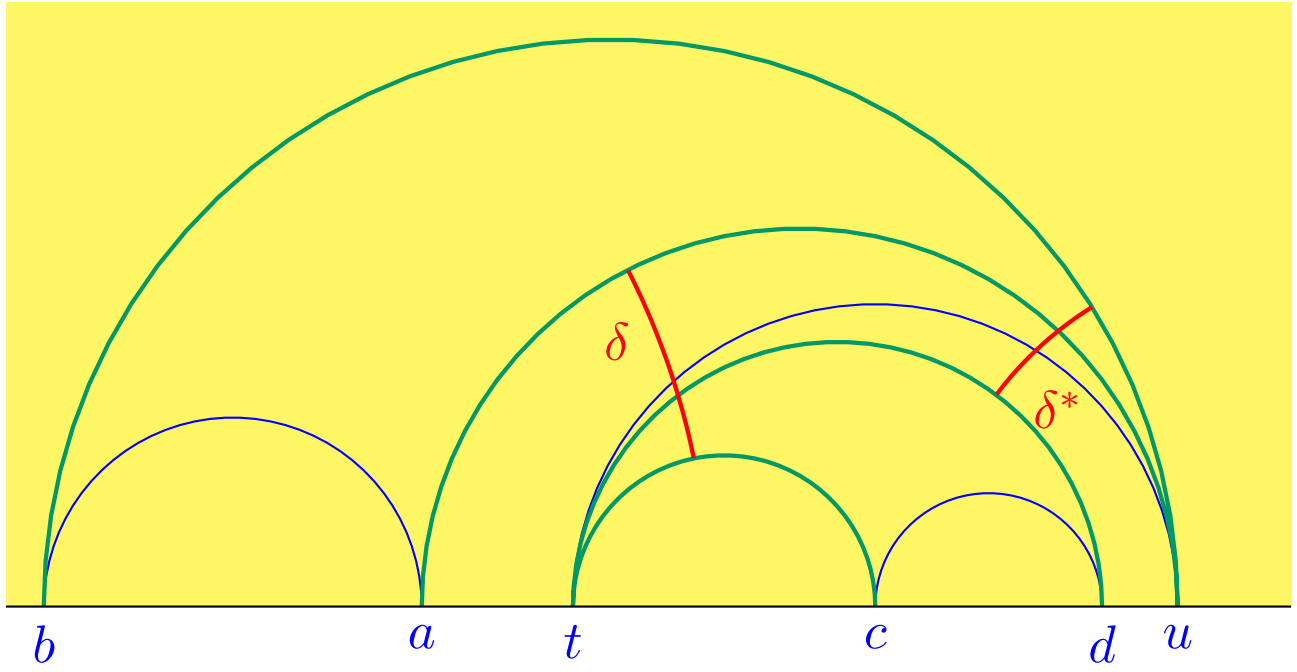}
	\caption{The distances $\delta$ and $\delta^*$.}
	\label{S2:Fig:DistAltTwist}
\end{figure}

Using this expression we can give another geometric interpretation of the twist $\tau_\alpha$. Indeed, denote by $\sigma(\beta_1,\alpha)$ the (non-closed) simple geodesic of $S_0$ which lifts as the geodesic $(a,u)$ of $\mathbf{H}$. The geodesic $\sigma(\beta_1,\alpha)$ is contained into the pair of pants to the left of $\alpha$ and asymptotically winds around $\beta_1$ at time $-\infty$ and around $\alpha$ at time $+\infty$. Define similarly the geodesics $\sigma(\beta_1^{-1},\alpha),\sigma(\beta_2,\alpha^{-1})$ and $\sigma(\beta_2^{-1},\alpha^{-1})$ of $S_0$ which respectively lift as the geodesics $(b,u),(c,t)$ and $(d,t)$ (see Figure \ref{S2:Fig:DistAltTwist}). Let:
\begin{align*}
	\delta = & d\big((a,u),(c,t)\big) \\
	\delta^* = & d\big((b,u),(d,t)\big).
\end{align*}
Since $(a,b)$ and $(c,d)$ are separated by $(t,u)$, the cross ratios $[t:u:a:c]$ and $[t:u:b:d]$ are negative (indeed, take $t=0$ and $u=\infty$ and the conclusion follows immediately). Hence using (\ref{S2:Eq:CRDist}) we have:
\begin{align*}
	\cosh\delta = & 1-2[t:u:a:c]\\
	\cosh\delta^* = & 1-2[t:u:b:d],
\end{align*}
and:
\begin{equation}\label{S2:Eq:AltExpTwist}
	\tau_\alpha = \frac{1}{2}\log\bigg(\frac{\cosh\delta-1}{2}\bigg) + \frac{1}{2}\log\bigg(\frac{\cosh\delta^*-1}{2}\bigg) = \log\sinh\Big(\frac{\delta}{2}\Big)+\log\sinh\Big(\frac{\delta^*}{2}\Big).
\end{equation}

Denote by $c_0$ (resp. by $c_0^*$) the common perpendicular geodesic arc between $\sigma(\beta_1,\alpha)$ and $\sigma(\beta_2,\alpha^{-1})$ (resp. between $\sigma(\beta_1^{-1},\alpha)$ and $\sigma(\beta_2^{-1},\alpha^{-1})$) such that $\delta=\ell_{c_0}$ (resp. such that $\delta^*=\ell_{c_0^*}$). For $n\in\mathbf{Z}$, we denote by $c_n$ the common perpendicular geodesic arc of $S_0$ between $\alpha$ and $\beta_1$ obtained from $c_0$ by performing $n$ Dehn twists along $\alpha$. We similarly define $c_n^*$, and $\delta_n=\ell_{c_n}$ and $\delta_n^*=\ell_{c_n^*}$.

Let us denote by $A\in\Gamma_0$ the hyperbolic translation along the axis $(t,u)$ of length $\ell_\alpha$. We have:
\begin{align*}
	\cosh\delta_n = & 1-2[t:u:A^na:c] \\
	\cosh\delta_n^* = & 1-2[t:u:A^nb:d].
\end{align*}
It follows:
\[
	\sinh^2\Big(\frac{\delta_n}{2}\Big) = -[t:u:A^na:c] = -[t:u:a:c][t:u:A^na:a] = e^{n\ell_\alpha}\sinh^2\Big(\frac{\delta}{2}\Big).
\]
Exchanging $a,c$ for $b,d$, we also have:
\[
	\sinh^2\Big(\frac{\delta_n^*}{2}\Big) = e^{n\ell_\alpha}\sinh\Big(\frac{\delta^*}{2}\Big).
\]

The alternative expression (\ref{S2:Eq:AltExpTwist}) provides an explaination for the appearance of some of the terms in the expression of $g_\WP(\nabla\tau_\alpha,\nabla\tau_\alpha)$ we compute in Section \ref{S4}.

\subsection{Hamiltonian aspects of the cross ratio}\label{S2:Subsec:Hamilton}

Wolpert computed in \cite{Wol83} the gradient of functions defined on $\mathcal{T}_g$ using cross ratios. These gradients are \emph{Poincaré series} of integrable holomorphic functions on $\mathbf{H}$. Given a holomorphic function $f\in L^1(\mathbf{H})$, its Poincaré series is defined as:
\[
	\Theta f= \sum_{\gamma\in\Gamma_0}f\circ\gamma\cdot(\gamma')^2.
\]
We also define its \emph{absolute Poincaré series} by:
\[
	\Xi|f| = \sum_{\gamma\in\Gamma_0}|f\circ\gamma|\cdot|\gamma'|^2.
\]
The assumptions that $f$ is holomorphic and integrable on $\mathbf{H}$ imply that $\Theta f$ and $\Xi|f|$ converge uniformly on the compact subsets of $\mathbf{H}$.

Let us recall the results of Wolpert on the Hamiltonian properties of the cross ratio. Following the notations of \cite{Wol83}, we let:
\[
	K(a,b,c,d)(z) = -\frac{1}{\pi}\frac{[a:b:c:d](a-b)(c-d)}{(z-a)(z-b)(z-c)(z-d)}.
\]
We also define:
\[
	k(a,b,c,d) = \frac{K(a,b,c,d)}{[a:b:c:d]}.
\]
\begin{Rem}
	By a direct computation, if $\gamma$ is a Möbius transformation and $\mathbf{m}\in\mathbf{R}^4$, we have:
	\begin{equation}\label{S2:Eq:TensorK}
		k(\mathbf{m})\circ\gamma\cdot(\gamma')^2 = k(\gamma^{-1}\cdot\mathbf{m}),
	\end{equation}
	where $\mathbf{m}\mapsto\gamma^{-1}\cdot\mathbf{m}$ denotes the diagonal action of $\gamma^{-1}$ on $\mathbf{R}^4$.
\end{Rem}

Poincaré series of the form $\Theta K$ and $\Theta k$ represent gradients of functions defined on $\mathcal{T}_g$ using cross ratios of real numbers. As a first illustration of this, Hejhal gave in \cite{Hej78} another expression of the Petersson series $\theta\omega_\alpha$ appearing in the expression of $\frac{\partial}{\partial\tau_\alpha}$, which is the symplectic gradient of $-\ell_\alpha$. This other expression involves a Poincaré series of the form $\Theta k$.

Indeed, if we lift the geodesic $\alpha$ to the axis $(r,a)$ and if $A\in\Gamma_0$ is the hyperbolic translation with attractive and repelling fixed points $a$ and $r$ of length $\ell_\alpha(S_0)$, we have, for any $t\in\bar{\mathbf{R}}\backslash\{r,a\}$:
\begin{equation}\label{S2:Eq:HejhalInfTwist}
	\frac{\partial}{\partial\tau_\alpha} = - i\lambda_\mathbf{H}^{-2}\bar{\Theta k(r,a,At,t)}.
\end{equation}
More generally, we have:

\begin{Theo}[\cite{Wol83}]
	Let $\mu\in HB(\Gamma_0)$ and $a,b,c,d\in\bar{\mathbf{R}}$ be distinct real numbers. We have:
	\[
		\frac{\d}{\d t}[f^{t\mu}(a):f^{t\mu}(b):f^{t\mu}(c):f^{t\mu}(d)]\Big|_{t=0} = g_\WP\Big(\mu,\lambda_\mathbf{H}^{-2}\bar{\Theta K(a,b,c,d)}\Big),
	\]
	and:
	\[
		\frac{\d}{\d t}\log[f^{t\mu}(a):f^{t\mu}(b):f^{t\mu}(c):f^{t\mu}(d)]\Big|_{t=0} = g_\WP\Big(\mu,\lambda_\mathbf{H}^{-2}\bar{\Theta k(a,b,c,d)}\Big).
	\]
\end{Theo}

We immediately deduce expressions for the differentials of Fenchel-Nielsen coordinates, in particular this gives another proof of (\ref{S2:Eq:GardinerInfTwist}). We additionally deduce:

\begin{Cor}\label{S2:Cor:DiffTwist}
	Using the same notations as in Lemma \ref{S2:Lem:TwistCR}, we have:
	\[
		\d\tau_\alpha = \omega_\WP\bigg(i\frac{\lambda_\mathbf{H}^{-2}}{2}\Big(\bar{\Theta k(t,u,a,c)}+\bar{\Theta k(t,u,b,d)}\Big),~.~\bigg)
	\]
\end{Cor}

\begin{Rem}
	Using Wolpert's magic formula, we can deduce that $\d\tau_\alpha=\omega_\WP(\frac{\partial}{\partial\ell_\alpha},~.~)$, thus according to Corollary \ref{S2:Cor:DiffTwist}, we have:
	\begin{equation}\label{S2:Eq:DualFN}
		\frac{\partial}{\partial\ell_\alpha} = i\frac{\lambda_\mathbf{H}^{-2}}{2}\Big(\bar{\Theta k(t,u,a,c)}+\bar{\Theta k(t,u,b,d)}\Big) = i\nabla\tau_\alpha.
	\end{equation}
	However we will give a new proof of Wolpert's formula in Section \ref{S3}. We therefore propose another way of proving (\ref{S2:Eq:DualFN}), which will eventually yield our new proof of Wolpert's formula.
\end{Rem}

It appears Poincaré series of the form $\Theta k$ play a central role in the computation of the coefficients of the Weil-Petersson metric in Fenchel-Nielsen coordinates. Our main tool will be the following:

\begin{Lem}\label{S2:Lem:ScalFunK}
	Let $\mathbf{m},\mathbf{n}\in\mathbf{R}^4$ be such that $m_i\neq m_j$ and $n_i\neq n_j$ for $i\neq j$. We have:
	\[
		\iint_\mathbf{H}\lambda_\mathbf{H}^{-2}(z)\bar{k(\mathbf{m})(z)}k(\mathbf{n})(z)\d x\d y = C(\mathbf{m})^T\Lambda(\mathbf{m},\mathbf{n})C(\mathbf{n}),
	\]
	where $C(\mathbf{m}),C(\mathbf{n})\in\mathbf{R}^4$ and $\Lambda(\mathbf{m},\mathbf{n})\in\mathscr{M}_4(\mathbf{C})$ are defined by:
	\[
		C(\mathbf{m})_i = (m_1-m_2)(m_3-m_4)\prod_{j\neq i}\frac{1}{m_i-m_j},
	\]
	and $\Lambda(\mathbf{m},\mathbf{n})=G(\mathbf{m},\mathbf{n})+i\Omega(\mathbf{m},\mathbf{n})$ with:
	\begin{align*}
		G(\mathbf{m},\mathbf{n})_{ij} = & \frac{1}{4\pi}(m_i-n_j)^2\log|m_i-n_j| \\
		\Omega(\mathbf{m},\mathbf{n})_{ij} = & -\frac{1}{8}(m_i-n_j)^2\sign(m_i-n_j),
	\end{align*}
	with the convention that $G(\mathbf{m},\mathbf{n})_{ij}=\Omega(\mathbf{m},\mathbf{n})_{ij}=0$ if $m_i=n_j$.
\end{Lem}

\begin{proof}
    Let us compute the integral:
    \[
        I = \iint_\mathbf{H}\frac{y^2\d x\d y}{(\bar{z}-a)(\bar{z}-b)(\bar{z}-c)(\bar{z}-d)(z-p)(z-q)(z-r)(z-s)}.
    \]
    Performing a partial fraction decomposition we have:
    \begin{align*}
        \frac{1}{(\bar{z}-a)(\bar{z}-b)(\bar{z}-c)(\bar{z}-d)(z-p)(z-q)(z-r)(z-s)} = & \frac{A_a(y)}{x-a-iy}+\cdots+\frac{A_d(y)}{x-d-iy} \\
        & + \frac{B_p(y)}{x-p+iy}+\cdots+\frac{B_s(y)}{x-s+iy},
    \end{align*}
    where:
    \begin{align*}
        A_a(y) = & \frac{C_a}{(2iy+a-p)(2iy+a-q)(2iy+a-r)(2iy+a-s)} \\
        C_a = & \frac{1}{(a-b)(a-c)(a-d)} \\
        B_p(y) = & \frac{D_p}{(2iy+a-p)(2iy+b-p)(2iy+c-p)(2iy+d-p)} \\
        D_p = & \frac{1}{(p-q)(p-r)(p-s)},
    \end{align*}
    and the coefficients $A_b(y),A_c(y),A_d(y),C_b,C_c,C_d,B_q(y),B_r(y),B_s(y),D_q,D_r,D_s$ are defined similarly. We have:
    \[
        \int_{-\infty}^{+\infty}\bigg(\frac{A_a(y)}{x-a-iy}+\cdots+\frac{A_d(y)}{x-d-iy}\bigg)\d x = \lim_{R\to\infty}\int_{-R}^R\bigg(\frac{A_a(y)}{x-a-iy}+\cdots+\frac{A_d(y)}{x-d-iy}\bigg)\d x,
    \]
    and:
    \[
        \int_{-R}^R\frac{\d x}{x-a+iy} = \frac{1}{2}\log\bigg(\frac{(R-a)^2+y^2}{(R+a)^2+y^2}\bigg)+i\bigg(\arctan\bigg(\frac{R-a}{y}\bigg)+\arctan\bigg(\frac{R+a}{y}\bigg)\bigg) \xrightarrow[R\to\infty]{}i\pi.
    \]
    Doing the same for the terms associated with $p,q,r,s$, we have:
    \[
        I = i\pi\int_0^\infty y^2\Big(A_a(y)+\cdots+A_d(y)-B_p(y)-\cdots-B_s(y)\Big)\d y.
    \]
    Decomposing once again into partial fractions:
    \[
        \frac{y^2}{(2iy+a-p)(2iy+a-q)(2iy+a-r)(2iy+a-s)} = -\frac{(a-p)^2D_p}{4(2iy+a-p)}-\cdots-\frac{(a-s)^2D_s}{4(2iy+a-s)},
    \]
    If $a=p$, the term $(a-p)^2D_p$ vanishes and does not contribute to the integral. We can therefore assume $a\neq p$.
    \begin{align*}
        \int_0^R\frac{\d y}{2iy+a-p} = & \frac{1}{2}\arctan\bigg(\frac{2R}{a-p}\bigg) - \frac{i}{4}\log\bigg(1+\Big(\frac{2R}{a-p}\Big)^2\bigg) \\
        = & \frac{\pi}{4}\sign(a-p) +\underset{R\to\infty}{o}(1) - \frac{i}{4}\log\bigg(1+\Big(\frac{2R}{a-p}\Big)^2\bigg).
    \end{align*}
    We can notice that we have:
    \[
        \left\{\begin{array}{rrrrrrrl}
            D_p & + & D_q & + & D_r & + & D_s & = 0 \\
            pD_p & + & qD_q & + & rD_r & + & sD_s & = 0 \\
            p^2D_p & + & q^2D_q & + & r^2D_r & + & s^2D_s & = 0
        \end{array}\right.,
    \]
    hence we have:
    \[
        (a-p)^2D_p+(a-q)^2D_q+(a-r)^2D_r+(a-s)^2D_s=0,
    \]
    which yields:
    \begin{align*}
        (a-p)^2D_p\log\bigg(1+\Big(\frac{2R}{a-p}\Big)^2\bigg) & + \cdots + (a-s)^2D_s\log\bigg(1+\Big(\frac{2R}{a-s}\Big)^2\bigg) \\
        = & -2(a-p)^2D_p\log|a-p| - \cdots - 2(a-s)^2D_s\log|a-s| + \underset{R\to\infty}{o}(1).
    \end{align*}
    Hence:
    \[
        \int_0^\infty y^2A_a(y)\d y = -\frac{C_a}{16}\left(\begin{array}{c}
            (a-p)^2(\pi\sign(a-p)+2i\log|a-p|) \\
            (a-q)^2(\pi\sign(a-q)+2i\log|a-q|) \\
            (a-r)^2(\pi\sign(a-r)+2i\log|a-r|) \\
            (a-s)^2(\pi\sign(a-s)+2i\log|a-s|)
        \end{array}\right)^T\cdot\left(\begin{array}{c}
            D_p \\
            D_q \\
            D_r \\
            D_s
        \end{array}\right)
    \]
    Using similar computations with the other coefficients $A$ and $B$, we obtain:
    \[
        \int_0^\infty\Big(B_p(y)+\cdots+B_s(y)\Big)\d y = -\int_0^\infty\Big(A_a(y)+\cdots+A_d(y)\Big)\d y,
    \]
    which yields the conclusion.
\end{proof}

Let us denote by $\Sigma(\mathbf{m},\mathbf{n})\in\mathscr{M}_4(\mathbf{R})$ the matrix defined by:
\[
	\Sigma(\mathbf{m},\mathbf{n})_{ij} = \sign(m_i-n_j),
\]
with the convention that $\sign(0)=0$. We will call $\Sigma(\mathbf{m},\mathbf{n})$ the \emph{position matrix of $\mathbf{m}$ and $\mathbf{n}$}. We used in the proof of Lemma \ref{S2:Lem:ScalFunK} the fact that:
\begin{equation}\label{S2:Eq:VanDer}
	\left\{\begin{array}{rrrrrrrrl}
		C(\mathbf{n})_1 & + & C(\mathbf{n})_2 & + & C(\mathbf{n})_3 & + & C(\mathbf{n})_4 & = & 0 \\
		n_1C(\mathbf{n})_1 & + & n_2C(\mathbf{n})_2 & + & n_3C(\mathbf{n})_3 & + & n_4C(\mathbf{n})_4 & = & 0 \\
		n_1^2C(\mathbf{n})_1 & + & n_2^2C(\mathbf{n})_2 & + & n_3^2C(\mathbf{n})_3 & + & n_4^2C(\mathbf{n})_4 & = & 0
	\end{array}\right.
\end{equation}
Because of (\ref{S2:Eq:VanDer}), if $\Sigma(\mathbf{m},\mathbf{n})$ is constant linewise or columnwise, then:
\begin{equation}\label{S2:Eq:VanishPos}
	C(\mathbf{m})^T\Omega(\mathbf{m},\mathbf{n})C(\mathbf{n})=0.
\end{equation}
The assumption that $\Sigma(\mathbf{m},\mathbf{n})$ is constant linewise or columnwise can even be weakened: if $\Sigma(\mathbf{m},\mathbf{n})$ is constant linewise (resp. columnwise) except some entries that equal 0, the vanishing entries can be counted either as +1 or -1 depending on the sign of the other entries of the line (resp. the column) they belong to, and (\ref{S2:Eq:VanishPos}) holds.

The following lemma will ensure that we can exchange sums defining Poincaré series and integrals defining the Weil-Petersson metric.

\begin{Lem}\label{S2:Lem:ExchSumInt}
	Let $f,h\colon\mathbf{H}\longrightarrow\mathbf{C}$ be two holomorphic integrable functions. We have:
	\[
		\sum_{\gamma\in\Gamma_0}\iint_\mathbf{H}y^2|f(z)|\cdot|h\circ\gamma(z)|\cdot|\gamma'(z)|^2\d x\d y<\infty.
	\]
\end{Lem}

\begin{proof}
	Let us denote by $K_0\subset\mathbf{H}$ a relatively compact fundamental domain for the action of $\Gamma_0$ on $\mathbf{H}$. We have:
	\begin{align*}
		\sum_{\gamma\in\Gamma_0}\iint_\mathbf{H}y^2|f(z)|\cdot|h\circ\gamma(z)|\cdot|\gamma'(z)|^2\d x\d y = & \iint_\mathbf{H}y^2|f(z)|\Xi|h|(z)\d x\d y \\
		= & \sum_{\gamma\in\Gamma_0}\iint_{\gamma(K_0)}y^4|f(z)|\Xi|h|(z)\frac{\d x\d y}{y^2} \\
		= & \sum_{\gamma\in\Gamma_0}\iint_{K_0}y^4|\gamma'(z)|^4|f\circ\gamma(z)|\Xi|h|\circ\gamma(z)\frac{\d x\d y}{y^2}.
	\end{align*}
	We have $\Xi|h|\circ\gamma\cdot|\gamma'|^2 = \Xi|h|$, hence:
	\begin{align*}
		\sum_{\gamma\in\Gamma_0}\iint_{K_0}y^4|\gamma'(z)|^4|f\circ\gamma(z)|\Xi|h|\circ\gamma(z)\frac{\d x\d y}{y^2} = & \sum_{\gamma\in\Gamma_0}\iint_{K_0}y^4|f\circ\gamma(z)|\cdot|\gamma'(z)|^2\Xi|h|(z)\frac{\d x\d y}{y^2} \\
		= & \iint_{K_0}y^2\Xi|f|(z)\Xi|h|(z)\d x\d y.
	\end{align*}
	Since the series $\Xi|f|$ and $\Xi|h|$ converge uniformly on the compact subsets of $\mathbf{H}$, their sums are continuous on $K_0$ and we therefore have:
	\[
		\iint_{K_0}y^2\Xi|f|(z)\Xi|h|(z)\d x\d y<\infty.
	\]
\end{proof}

\begin{Rems}
	\begin{itemize}[label=$\bullet$]
		\item The function $\lambda_\mathbf{H}^{-4}\Xi|f|\Xi|h|$ is $\Gamma_0$-invariant and therefore induces a well-defined function on $S_0$, and we have:
		\[
			\iint_{K_0}y^2\Xi|f|(z)\Xi|h|(z)\d x\d y = \iint_{S_0}\lambda_\mathbf{H}^{-4}\Xi|f|\Xi|h|\d\sigma,
		\]
		where $\d\sigma$ is the hyperbolic area element on $S_0$.
		\item Using similar computations, we have:
		\begin{equation}\label{S2:Eq:IntPoincareSeries}
			\iint_{S_0}\lambda_\mathbf{H}^{-4}\bar{\Theta f}\Theta h\d\sigma = \iint_\mathbf{H}y^2\bar{f(z)}\Theta h(z)\d x\d y.
		\end{equation}
	\end{itemize}
\end{Rems}

\section{A new proof of Wolpert's magic formula}\label{S3}

Let $\mathscr{P}$ be a pants decomposition of $S_0$. On the one hand, since we have $\nabla\ell_\alpha=i\frac{\partial}{\partial\tau_\alpha}$ for all $\alpha\in\mathscr{P}$, Wolpert's magic formula {\color{red}} is equivalent to having $\nabla\tau_\alpha=-i\frac{\partial}{\partial\ell_\alpha}$ for each $\alpha\in\mathscr{P}$.

On the other hand we computed in Corollary \ref{S2:Cor:DiffTwist}  a formula for the gradient $\nabla\tau_\alpha$, and we can use Lemma \ref{S2:Lem:ScalFunK} together with Lemma \ref{S2:Lem:ExchSumInt} to compute $\omega_\WP(\nabla\tau_\alpha,\nabla\tau_{\alpha'})$ and prove by duality that we have $\frac{\partial}{\partial\ell_\alpha}=i\nabla\tau_\alpha$.

In order to compute $\omega_\WP(\nabla\tau_\alpha,\nabla\tau_{\alpha'})$ using Lemma \ref{S2:Lem:ScalFunK}, we have to take into account the relative positions of the lifts of the curves used to define the twists $\tau_\alpha$ and $\tau_{\alpha'}$. These relative positions will become even more important when we will focus on the computation of the Riemannian metric $g_\WP$ in Section \ref{S4}.

\begin{Def}
	Let $\mathscr{P}$ be a pants decomposition of $S_0$ and $\alpha,\alpha',\beta_1,\beta_2,\beta_1',\beta_2'\in\mathscr{P}$ be such that $\alpha\neq\alpha'$ and $\tau_\alpha$ is determined using $\beta_1$ and $\beta_2$ and $\tau_{\alpha'}$ is determined using $\beta_1'$ and $\beta_2'$. We say that $\alpha$ and $\alpha'$ are \emph{neighbors} if $\{\alpha,\alpha'\}\cap\{\beta_1,\beta_2,\beta_1',\beta_2'\}\neq\emptyset$ (seen as unoriented curves). We say that $\alpha$ and $\alpha'$ are \emph{coneighbors} if $\{\beta_1,\beta_2\}\cap\{\beta_1',\beta_2'\}\neq\emptyset$.
	
	The curve $\alpha$ is said to be a \emph{self-neighbor} if $\alpha=\beta_1=\beta_2$ and a \emph{self-coneighbor} if the pairs of pants to the left and to the right of $\alpha$ are different and if $\beta_1=\beta_2$.
\end{Def}

We can enumerate all the possible configurations of neighbor and coneighbor curves; these configurations are displayed in Appendix \ref{AppA}. The different configurations of pairs of curves have consequences on the relative positions of the lifts on $\mathbf{H}$.

\begin{Rem}
	Let $S_{g,n}$ be a connected surface with genus $g$ and $n$ boundaries, with $3g-3+n>0$ and let $\mathscr{P}$ be a pants decomposition of $S_{g,n}$. There are no neighboring or coneighboring relations in $\mathscr{P}$ (i.e. $\mathscr{P}$ contains no self-neighbors, self-coneighbors and no pairs of neighbors or coneighbors) if and only if $g=0$ and $n=4$. 
\end{Rem}

\begin{Def}
    Let $(t,u),(v,w),(a,b),(c,d),(p,q),(r,s)$ be axes of elements of $\Gamma_0$. We say that these axes are \emph{in position I} if:
    \begin{enumerate}[label=\textup{(\roman*)}]
        \item\label{S3:Def:Positions:Item1} they are all disjoint;
        \item $(a,b)$ is to the right of $(t,u)$ and $(c,d)$ is to the left of $(t,u)$ (or conversely);
        \item $(p,q)$ is to the right of $(v,w)$ and $(r,s)$ is to the left of $(v,w)$ (or conversely);
        \item the common perpendiculars between $(t,u)$ and $(a,b)$ and between $(t,u)$ and $(c,d)$ are disjoint from the axes $(v,w),(p,q)$ and $(r,s)$;
        \item the common perpendiculars between $(v,w)$ and $(p,q)$ and between $(v,w)$ and $(r,s)$ are disjoint from the axes $(t,u),(a,b)$ and $(c,d)$.
    \end{enumerate}
    We say that these axes are \emph{in position II} if, instead of \ref{S3:Def:Positions:Item1} they fulfill:
    \begin{enumerate}[label=\textup{(\roman*}$^\prime$\textup{)}]
        \item all these axes are disjoint, except that one of the axes $(a,b),(c,d)$ is equal to one of $(p,q),(r,s)$.
    \end{enumerate}
    We say that these axes are \emph{in position III} if, instead of \ref{S3:Def:Positions:Item1} they fulfill:
    \begin{enumerate}[label=\textup{(\roman*}$^{\prime\prime}$\textup{)}]
        \item all these axes are disjoint, except that $(t,u)$ is one of the axes $(p,q),(r,s)$ and $(v,w)$ is one of the axes $(a,b),(c,d)$.
    \end{enumerate}
    We say that these axes are \emph{in position IV} if, instead of \ref{S3:Def:Positions:Item1}, they fulfill:
    \begin{enumerate}[label=\textup{(\roman*}$^{\prime\prime\prime}$\textup{)}]
        \item all these axes are disjoint, except that $(t,u)$ is one of the axes $(p,q),(r,s)$.
    \end{enumerate}
\end{Def}

\begin{figure}[H]
	\centering
	\includegraphics[page=4]{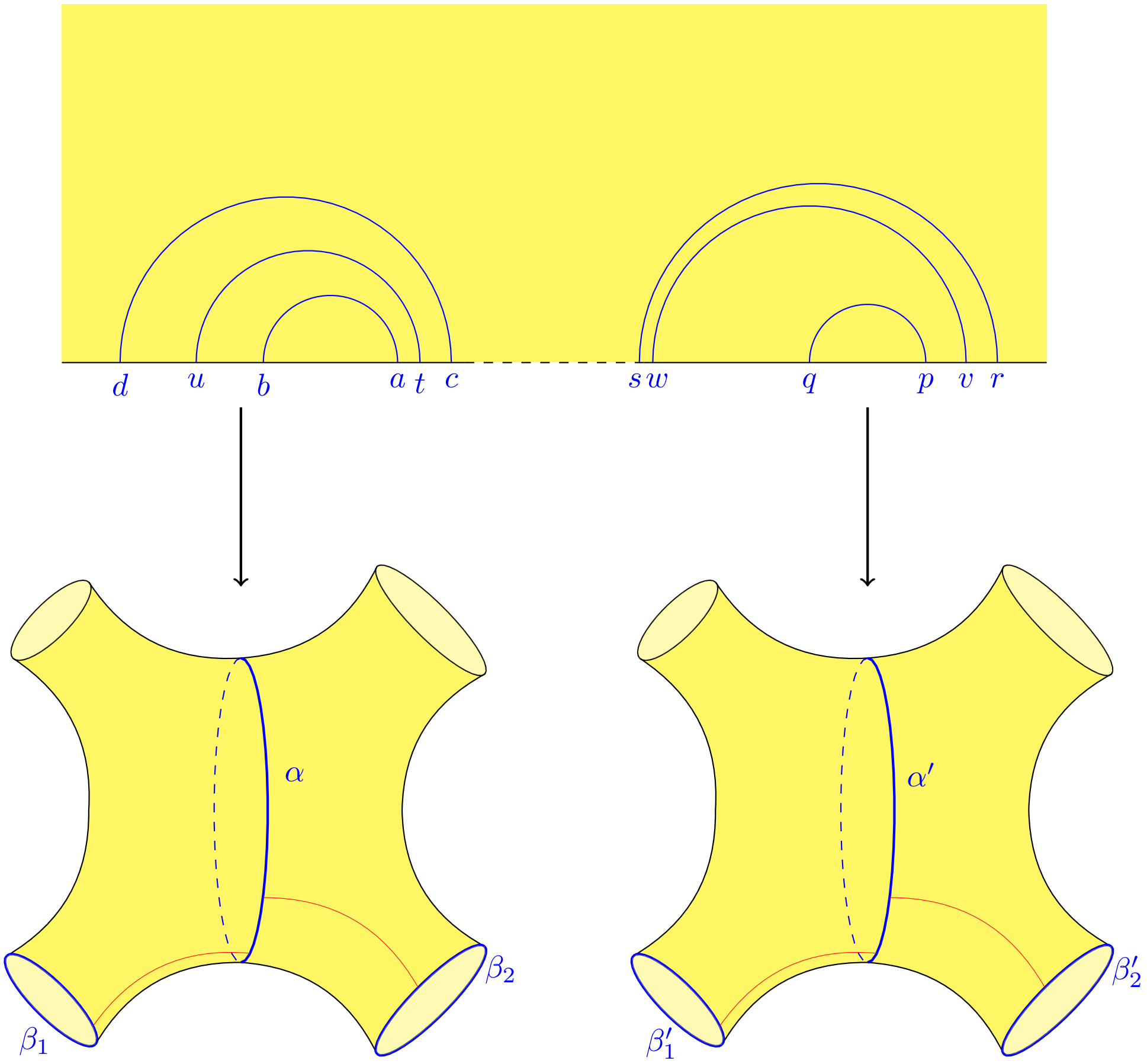}
	\caption{Lift in position I of six geodesics of $S_0$.}
	\label{S3:Fig:LiftAxes}
\end{figure}

\begin{Ex}
    An example of axes in position I is given on Figure \ref{S3:Fig:LiftAxes}.
\end{Ex}

\begin{Rem}
	Let $\mathscr{P}$ be a pants decomposition of $S_0$ and $\alpha,\alpha',\beta_1,\beta_2,\beta_1',\beta_2'\in\mathscr{P}$ be such that $\tau_\alpha$ is defined using $\beta_1$ and $\beta_2$ and $\tau_{\alpha'}$ is defined using $\beta_1'$ and $\beta_2'$. We lift these geodesics respectively to the axes $(t,u),(v,w),(a,b),(c,d),(p,q),(r,s)$. If $\alpha$ and $\alpha$ are neither neighbors nor coneighbors, then these axes will be in position I. If $\alpha$ and $\alpha'$ are coneighbors, these axes or their images under elements of $\Gamma_0$ will also be in positions II, and if $\alpha$ and $\alpha'$ are neighbors, these axes or their images will also be in positions III or IV.
\end{Rem}

\begin{Lem}\label{S3:Lem:IntNull}
    Let $(t,u),(v,w),(a,b),(c,d),(p,q),(r,s)$ be axes in position I, II, III or IV and let $\mathbf{m}\in\{(t,u,a,c),(t,u,b,d)\}$ and $\mathbf{n}\in\{(v,w,p,r),(v,w,q,s)\}$. We have:
    \[
        C(\mathbf{m})^T\Omega(\mathbf{m},\mathbf{n})C(\mathbf{n})=0.
    \]
\end{Lem}

\begin{proof}
    It is suffcient to compute the position matrix $\Sigma(\mathbf{m},\mathbf{n})$. Let us assume first that the axes are in position I and that $(a,b)$ is to the left of $(t,u)$, $(p,q)$ is to the left of $(v,w)$, and that the endpoints $a,b,c,d,p,q,r,s$ are chosen so that $(t,u)$ is to right of $(a,b)$ and to the left of $(c,d)$, and $(v,w)$ is to the right of $(p,q)$ and to the left of $(r,s)$.
    
    Under these assumptions, the cyclic order of the endpoints of $(a,b),(c,d)$ and $(t,u)$ on $\bar{\mathbf{R}}$ is $a,t,c,d,u,b$ and the cyclic order of the endpoints of $(p,q),(r,s)$ and $(v,w)$ is $p,v,r,s,w,q$. Two scenarios can occur:
    \begin{itemize}[label=$\bullet$]
        \item all of the points $p,q,r,s,v,w$ are to the left (resp. to the right) of all of the points $a,b,c,d,t,u$, in which case the entries of $\Sigma(\mathbf{m},\mathbf{n})$ are all $+1$ (resp. $-1$). This yields $C(\mathbf{m})^T\Omega(\mathbf{m},\mathbf{n})C(\mathbf{n})=0$.
        \item the points $p,q,r,s,v,w$ are clustered between two consecutive points of $a,b,c,d,t,u$ (resp. the points $a,b,c,d,t,u$ are clustered between two consecutive points of $p,q,r,s,v,w$), in which case the position matrix $\Sigma(\mathbf{m},\mathbf{n})$ is linewise constant (resp. columnwise constant), which yields $C(\mathbf{m})^T\Omega(\mathbf{m},\mathbf{n})C(\mathbf{n})=0$.
    \end{itemize}
    If the axes are in position II, III or IV, some entries of the position matrix vanish, and $\Sigma(\mathbf{m},\mathbf{n})$ becomes constant linewise or columnwise, except some coefficient that equal 0. In this case we still have $C(\mathbf{m})^T\Omega(\mathbf{m},\mathbf{n})C(\mathbf{n})=0$.
\end{proof}

\begin{Cor}\label{S3:Cor:DualFN}
    We have $\frac{\partial}{\partial\ell_\alpha}=i\nabla\tau_\alpha$ for every $\alpha\in\mathscr{P}$.
\end{Cor}

\begin{proof}
    Let $\alpha,\alpha',\beta_1,\beta_2,\beta_1',\beta_2'\in\mathscr{P}$ be such that $\tau_\alpha$ and $\tau_{\alpha'}$ are defined using respectively $\beta_1,\beta_2$ and $\beta_1',\beta_2'$. We lift $\alpha,\alpha',\beta_1,\beta_2,\beta_1',\beta_2'$ to the axes $(t,u),(v,w),(a,b),(c,d),(p,q),(r,s)$ respectively. Let $\mathbf{m}\in\{(t,u,a,c),(t,u,b,d)\}$ and $\mathbf{n}\in\{(v,w,p,r),(v,w,q,s)\}$. According to Lemma \ref{S2:Lem:ExchSumInt} and (\ref{S2:Eq:TensorK}), we have:
    \[
        \iint_\mathbf{H}\lambda_\mathbf{H}^{-2}(z)\bar{\Theta k(\mathbf{m})(z)}k(\mathbf{n})(z)\d x\d y = \sum_{\gamma\in\Gamma_0}\iint_\mathbf{H}\lambda_\mathbf{H}^{-2}(z)\bar{k(\gamma\cdot\mathbf{m})(z)}k(\mathbf{n})(z)\d x\d y,
    \]
    Since for each $\gamma\in\Gamma_0$, the axes $\gamma\cdot(t,u),\gamma\cdot(a,b)$ and $\gamma\cdot(b,d)$ are other lifts of $\alpha,\beta_1$ and $\beta_2$ respectively, the axes $\gamma\cdot(a,b),\gamma\cdot(c,d),(p,q),(r,s),\gamma\cdot(t,u),(v,w)$ are in position I, II, III or IV. Thus according to Lemma \ref{S3:Lem:IntNull} and (\ref{S2:Eq:IntPoincareSeries}), we have:
    \begin{equation}\label{S3:Cor:DualFN:Demo1}
        \Im\bigg[\iint_{S_0}\lambda_\mathbf{H}^{-4}\bar{\Theta k(\mathbf{m})}\Theta k(\mathbf{n})\d\sigma\bigg] = \Im\bigg[\iint_\mathbf{H}\lambda_\mathbf{H}^{-2}(z)\bar{\Theta k(\mathbf{m})(z)}k(\mathbf{n})(z)\d x\d y\bigg] =0.
    \end{equation}
    According to Corollary \ref{S2:Cor:DiffTwist}, we have:
    \begin{align*}
    		\nabla\tau_\alpha = & \frac{\lambda_\mathbf{H}^{-2}}{2}\big(\bar{\Theta k(t,u,a,c)}+\bar{\Theta k(t,u,b,d)}\big) \\
    		\nabla\tau_{\alpha'} = & \frac{\lambda_\mathbf{H}^{-2}}{2}\big(\bar{\Theta k(v,w,p,r)}+\bar{\Theta k(v,w,q,s)}\big),
    \end{align*}
    hence using (\ref{S3:Cor:DualFN:Demo1}) we deduce that $\omega_\WP(\nabla\tau_\alpha,\nabla\tau_{\alpha'})=0$.
    
    It follows that for every $\alpha,\alpha'\in\mathscr{P}$, according to (\ref{S2:Eq:GardinerInfTwist}), we have on the one hand:
    \[
        \delta_{\alpha\alpha'}=\d\tau_\alpha\Big(\frac{\partial}{\partial\tau_{\alpha'}}\Big) = g_\WP\Big(\nabla\tau_\alpha,\frac{\partial}{\partial\tau_\alpha}\Big) = g_\WP\Big(\nabla\tau_\alpha,-i\nabla\ell_\alpha\Big)=\d\ell_{\alpha'}(i\nabla\tau_\alpha),
    \]
    and on the other hand, using (\ref{S1:Eq:CompTriple}) we have:
    \[
        \d\tau_\alpha(i\nabla\tau_{\alpha'})= \omega_\WP(\nabla\tau_\alpha,\nabla_{\alpha'})=0.
    \]
    Hence  $(\d\ell_\alpha,\d\tau_\alpha)_{\alpha\in\mathscr{P}}$ is the dual base of $(i\nabla\tau_\alpha,\frac{\partial}{\partial\tau_\alpha})_{\alpha\in\mathscr{P}}$, which yields $i\nabla\tau_\alpha=\frac{\partial}{\partial\ell_\alpha}$ for all $\alpha\in\mathscr{P}$.
\end{proof}

\begin{Cor}
    Let $\mathscr{P}$ be a pants decomposition of $S_0$. We have:
    \[
        \omega_\WP=\sum_{\alpha\in\mathscr{P}}\d\ell_\alpha\wedge\d\tau_\alpha.
    \]
\end{Cor}

\begin{proof}
    Let us denote $\mathscr{P}=(\alpha_i)_{i=1}^{3g-3}$, $x_i=\ell_{\alpha_i}$ and $x_{3g-3+i}=\tau_{\alpha_i}$ for $i\in\{1,\ldots,3g-3\}$, and:
    \[
        \omega_\WP=\sum_{i<j}a_{ij}\d x_i\wedge\d x_j.
    \]
    We have:
    \begin{align*}
        a_{ij} = & \omega_\WP\Big(\frac{\partial}{\partial\ell_{\alpha_i}},\frac{\partial}{\partial\ell_{\alpha_j}}\Big)=\d\tau_{\alpha_i}\Big(\frac{\partial}{\partial\ell_{\alpha_j}}\Big)=0 \\
        a_{i,3g-3+j} = & \omega_\WP\Big(\frac{\partial}{\partial\ell_{\alpha_i}},\frac{\partial}{\partial\tau_{\alpha_j}}\Big) = \d\tau_{\alpha_i}\Big(\frac{\partial}{\partial\tau_{\alpha_j}}\Big) = \delta_{ij} \\
        a_{3g-3+i,3g-3+j} = & \omega_\WP\Big(\frac{\partial}{\partial\tau_{\alpha_i}},\frac{\partial}{\partial\tau_{\alpha_j}}\Big) = \d\ell_{\alpha_i}\Big(\frac{\partial}{\partial\tau_{\alpha_j}}\Big) = 0.
    \end{align*}
    Hence we can conclude that:
    \[
        \omega_\WP=\sum_{i=1}^{3g-3}\d x_i\wedge\d x_{3g-3+i}=\sum_{\alpha\in\mathscr{P}}\d\ell_\alpha\wedge\d\tau_\alpha.
    \]
\end{proof}

\section{The Riemannian pairing in Fenchel-Nielsen coordinates}\label{S4}

When rearranging the terms appearing in the computations of Lemma \ref{S2:Lem:ScalFunK}, we obtain a formula for the pairing:
\[
	\Re\iint_\mathbf{H}y^2\bar{k(\mathbf{m})(z)}k(\mathbf{n})(z)\d x\d y
\]
similar to the one computed by Riera in \cite[Lemma 3]{Rie05}. Let:
\[
	S(u) = (2u-1)\log\Big|\frac{u}{u-1}\Big|-2.
\]

\begin{Rem}
	Since we have $S(u)=S(1-u)$, if $(a,b),(p,q)$ are disjoint geodesic axes of $\mathbf{H}$ and $\delta$ is the distance between $(a,b)$ and $(p,q)$, we have:
	\[
		S([p:a:b:q]) = R(\cosh\delta),
	\]
	where we defined $R$ as (\ref{S1:Eq:DefFuncR}), and if $(a,b)$ and $(p,q)$ intersect with angle $\theta$, we have:
	\[
		S([p:a:b:q]) = R(\cos\theta).
	\]
\end{Rem}

We now re-order the terms of Lemma \ref{S2:Lem:ScalFunK} in order to obtain an expression involving cross ratios.

\begin{Lem}\label{S4:Lem:CompIntK}
	Let $a,b,c,d,p,q,r,s,v,w$ be distinct real numbers. We have:
	\begin{enumerate}[label=\textup{(\roman*)}]
		\item\label{S4:Lem:CompIntK:item1} $\begin{aligned}[t]
			8\pi\Re\iint_\mathbf{H}y^2\bar{k(a,b,c,d)(z)} & k(p,q,r,s)(z)\d x\d y \\
			= & S([p:a:c:r]) - S([p:a:d:r]) - S([p:b:c:r]) + S([p:b:d:r]) \\
			& - S([p:a:c:s]) + S([p:a:d:s]) + S([p:b:c:s]) - S([p:b:d:s]) \\
			& - S([q:a:c:r]) + S([q:a:d:r]) + S([q:b:c:r]) - S([q:b:d:r]) \\
			& + S([q:a:c:s]) - S([q:a:d:s]) - S([q:b:c:s]) + S([q:b:d:s]).
		\end{aligned}$
		\item\label{S4:Lem:CompIntK:item2} $\begin{aligned}[t]
			8\pi\Re\iint_\mathbf{H}y^2\bar{k(a,b,c,w)(z)} & k(p,q,r,w)(z)\d x \d y = \log\big|[b:a:p:q]\big| \\
			& + S([p:a:c:r]) - S([p:a:w:r]) - S([p:b:c:r]) + S([p:b:w:r]) \\
			& - S([p:a:c:w]) + S([p:b:c:w]) \\
			& - S([q:a:c:r]) + S([q:a:w:r]) + S([q:b:c:r]) - S([q:b:w:r]) \\
			& + S([q:a:c:w]) - S([q:b:c:w]).
		\end{aligned}$
		\item\label{S4:Lem:CompIntK:item3} $\begin{aligned}[t]
			8\pi\Re\iint_\mathbf{H}y^2\bar{k(a,b,v,w)(z)} & k(p,q,v,w)(z)\d x\d y = 2\log\big|[b:a:p:q]\big| \\
			& -S([p:a:w:v]) + S([p:b:w:v]) - S([p:a:v:w]) + S([p:b:v:w]) \\
			& + S([q:a:w:v]) - S([q:b:w:v]) + S([q:a:v:w]) - S([q:b:v:w]).
		\end{aligned}$
		\item\label{S4:Lem:CompIntK:item4} $\begin{aligned}[t]
			8\pi\Re\iint_\mathbf{H}y^2\bar{k(v,a,b,w)(z)} & k(v,p,q,w)(z) \d x\d y = 2 + \log\big|[v:b:a:q]\big|+\log\big|[v:q:p:w]\big| \\
			& + \log\big|[b:p:a:q]\big| + S([a:p:q:b]) \\
			& + S([v:a:b:w]) + S([v:p:q:w]) +S([v:a:w:q]) + S([w:b:v:p]) \\
			& - S([v:a:b:q]) - S([w:a:b:p]) - S([v:p:q:b]) - S([w:p:q:a]).
		\end{aligned}$
		\item\label{S4:Lem:CompIntK:item5} $\begin{aligned}[t]
			4\pi\iint_\mathbf{H}y^2|k(a,b,c,d)(z)|^2\d x\d y = & 4 - \log\big|[a:c:d:b]\big|-\log\big|[a:d:c:b]| \\
			& + S([a:b:c:d]) + S([a:b:d:c]).
		\end{aligned}$
	\end{enumerate}
\end{Lem}

\begin{proof}
	The computations are very similar in each case. Let us prove \ref{S4:Lem:CompIntK:item2}. According to Lemma \ref{S2:Lem:ScalFunK}, we have:
	\[
		4\pi\Re\iint_\mathbf{H}y^2\bar{k(a,b,c,w)(z)}k(p,q,r,w)(z)\d x\d y = C(\mathbf{m})^T G(\mathbf{m},\mathbf{n})C(\mathbf{n}),
	\]
	where $\mathbf{m}=(a,b,c,w)$ and $\mathbf{n}=(p,q,r,w)$. For convenience of notations, denote $C=C(\mathbf{m}),C'=C(\mathbf{n})$ and $G=G(\mathbf{m},\mathbf{n})$. We have:
	\[
		C = \left(\begin{array}{c}
			\frac{1}{a-c}-\frac{1}{a-w} \\
			-\frac{1}{b-c}+\frac{1}{b-w} \\
			-\frac{1}{a-c}+\frac{1}{b-c} \\
			\frac{1}{a-w}-\frac{1}{b-w}
		\end{array}\right), C' = \left(\begin{array}{c}
			\frac{1}{p-r}-\frac{1}{p-w} \\
			-\frac{1}{q-r}+\frac{1}{q-w} \\
			-\frac{1}{p-r}+\frac{1}{q-r} \\
			\frac{1}{p-w}-\frac{1}{q-w}
		\end{array}\right),
	\]
	and:
	\[
		G=\left(\begin{array}{cccc}
			(a-p)^2\log|a-p| & (a-q)^2\log|a-q| & (a-r)^2\log|a-r| & (a-w)^2\log|a-w| \\
			(b-p)^2\log|b-p| & (b-q)^2\log|b-q| & (b-r)^2\log|b-r| & (b-w)^2\log|b-w| \\
			(c-p)^2\log|c-p| & (c-q)^2\log|c-q| & (c-r)^2\log|c-r| & (c-w)^2\log|c-w| \\
			(w-p)^2\log|w-p| & (w-q)^2\log|w-q| & (w-r)^2\log|w-r| & 0
		\end{array}\right).
	\]
	Hence:
	\begin{align*}
		C^TGC' = & \frac{(C^TG)_1-(C^TG)_3}{p-r} - \frac{(C^TG)_1-(C^TG)_4}{p-w} \\
		& - \frac{(C^TG)_2-(C^TG)_3}{q-r} + \frac{(C^TG)_2-(C^TG)_4}{q-w}.
	\end{align*}
	We have:
	\begin{align*}
		(C^TG)_1 = & \frac{1}{a-c}\bigg((a-p)^2\log|a-p|-(c-p)^2\log|c-p|\bigg) \\
		& - \frac{1}{a-w}\bigg((a-p)^2\log|a-p|-(w-p)^2\log|w-p|\bigg) \\
		& - \frac{1}{b-c}\bigg((b-p)^2\log|b-p|-(c-p)^2\log|c-p|\bigg) \\
		& + \frac{1}{b-w}\bigg((b-p)^2\log|b-p|-(w-p)^2\log|w-p|\bigg) \\
		= & (a+c-2p)\log|a-p| + \frac{(c-p)^2}{a-c}\log\bigg|\frac{a-p}{c-p}\bigg| \\
		& - 	(a+w-2p)\log|a-p| - \frac{(w-p)^2}{a-w}\log\bigg|\frac{a-p}{w-p}\bigg| \\
		& - (b+c-2p)\log|b-p| - \frac{(c-p)^2}{b-c}\log\bigg|\frac{b-p}{c-p}\bigg| \\
		& + (b+w-2p)\log|b-p| + \frac{(w-p)^2}{b-w}\log\bigg|\frac{b-p}{w-p}\bigg| \\
		= & (c-p)\bigg(\log\bigg|\frac{a-p}{b-p}\bigg|+\frac{c-p}{a-c}\log\bigg|\frac{a-p}{c-p}\bigg|-\frac{c-p}{b-c}\log\bigg|\frac{b-p}{c-p}\bigg|\bigg) \\
		& - (w-p)\bigg(\log\bigg|\frac{a-p}{b-p}\bigg|+\frac{w-p}{a-w}\log\bigg|\frac{a-p}{w-p}\bigg|-\frac{w-p}{b-w}\log\bigg|\frac{b-p}{w-p}\bigg|\bigg)
	\end{align*}
	We therefore obtain:
	\begin{equation}\label{S4:Lem:CompIntK:Demo1}
		\begin{aligned}
			(C^TG)_1 = & (c-p)\bigg(\frac{a-p}{a-c}\log\bigg|\frac{a-p}{c-p}\bigg|-\frac{b-p}{b-c}\log\bigg|\frac{b-p}{c-p}\bigg|\bigg) \\
			& - (w-p)\bigg(\frac{a-p}{a-w}\log\bigg|\frac{a-p}{w-p}\bigg|-\frac{b-p}{b-w}\log\bigg|\frac{b-p}{w-p}\bigg|\bigg).
	\end{aligned}
	\end{equation}
	We obtain the expressions for the coefficient $(C^TG)_2$ (resp. $(C^TG)_3$) by changing $p$ for $q$ (resp. $r$) in (\ref{S4:Lem:CompIntK:Demo1}). The result is slightly different for the coefficient $(C^TG)_4$. We have:
	\[
		(C^TG)_4 = (c-w)\bigg(\frac{a-w}{a-c}\log\bigg|\frac{a-w}{c-w}\bigg|-\frac{b-w}{b-c}\log\bigg|\frac{b-w}{c-w}\bigg|\bigg).
	\]
	Thus:
	\begin{align*}
		\frac{(C^TG)_1-(C^TG)_3}{p-r} = & [p:a:c:r]\bigg(\frac{p-a}{a-r}\log\bigg|\frac{a-p}{c-p}\bigg|-\frac{c-r}{p-c}\log\bigg|\frac{a-r}{c-r}\bigg|\bigg) \\
		& - [p:a:w:r]\bigg(\frac{p-a}{a-r}\log\bigg|\frac{a-p}{w-p}\bigg|-\frac{w-r}{p-w}\log\bigg|\frac{a-r}{w-r}\bigg|\bigg) \\
		& - [p:b:c:r]\bigg(\frac{p-b}{b-r}\log\bigg|\frac{b-p}{c-p}\bigg|-\frac{c-r}{p-c}\log\bigg|\frac{b-r}{c-r}\bigg|\bigg) \\
		& + [p:b:w:r]\bigg(\frac{p-b}{b-r}\log\bigg|\frac{b-p}{w-p}\bigg|-\frac{w-r}{p-w}\log\bigg|\frac{b-r}{w-r}\bigg|\bigg) \\
		= & [p:a:c:r]\bigg(\frac{p-r}{a-r}\log\bigg|\frac{a-p}{c-p}\bigg|-\frac{p-r}{p-c}\log\bigg|\frac{a-r}{c-r}\bigg|+\log\big|[a:c:r:p]\big|\bigg) \\
		& - [p:a:w:r]\bigg(\frac{p-r}{a-r}\log\bigg|\frac{a-p}{w-p}\bigg|-\frac{p-r}{p-w}\log\bigg|\frac{a-r}{w-r}\bigg|+\log\big|[a:w:r:p]\big|\bigg) \\
		& - [p:b:c:r]\bigg(\frac{p-r}{b-r}\log\bigg|\frac{b-p}{c-p}\bigg|-\frac{p-r}{p-c}\log\bigg|\frac{b-r}{c-r}\bigg|+\log\big|[b:c:r:p]\big|\bigg) \\
		& + [p:b:w:r]\bigg(\frac{p-r}{b-r}\log\bigg|\frac{b-p}{w-p}\bigg|-\frac{p-r}{p-w}\log\bigg|\frac{b-r}{w-r}\bigg|+\log\big|[b:w:r:p]\big|\bigg)
	\end{align*}
	Let:
	\[
		S_1(u) = u\log\bigg|\frac{u}{u-1}\bigg| = \frac{1}{2}\bigg(S(u)+\log\bigg|\frac{u}{u-1}\bigg|\bigg)+1.
	\]
	We have:
	\begin{align*}
		\frac{(C^TG)_1-(C^TG)_3}{p-r} = & S_1([p:a:c:r]) - S_1([p:b:c:r]) - S_1([p:a:w:r]) + S_1([p:b:w:r]) \\
		& +\frac{p-c}{a-c}\log\bigg|\frac{a-p}{c-p}\bigg|-\frac{a-r}{a-c}\log\bigg|\frac{a-r}{c-r}\bigg|-\frac{p-c}{b-c}\log\bigg|\frac{b-p}{c-p}\bigg|+\frac{b-r}{b-c}\log\bigg|\frac{b-r}{c-r}\bigg| \\
		& -\frac{p-w}{a-w}\log\bigg|\frac{a-p}{w-p}\bigg|+\frac{a-r}{a-w}\log\bigg|\frac{a-r}{w-r}\bigg|+\frac{p-w}{b-w}\log\bigg|\frac{b-p}{w-p}\bigg|-\frac{b-r}{b-w}\log\bigg|\frac{b-r}{w-r}\bigg|.
	\end{align*}
	Repeating the same with the other terms, we have:
	\begin{align*}
		C^TGC' = & S_1([p:a:c:r]) - S_1([p:b:c:r]) - S_1([p:a:w:r]) + S_1([p:b:w:r]) \\
		& - S_1([q:a:c:r]) + S_1([q:b:c:r]) + S_1([q:a:w:r]) - S_1([q:b:w:r]) \\
		& + \log\big|[b:a:p:q]\big|.
	\end{align*}
	This yields the conclusion.
\end{proof}

Lemma \ref{S4:Lem:CompIntK} will be at the core of our computations for the Riemannian pairings $g_\WP(\nabla\tau_\alpha,\nabla\tau_\beta)$ and $g_\WP(\nabla\tau_\alpha,\nabla\ell_\beta)$.

\subsection{Twist-length gradient paring}

By a direct computation we can deduce an expression for the Riemannian pairings $g_\WP(\nabla\tau_\alpha,\nabla\ell_\beta)$.

\begin{Prop}\label{S4:Prop:LenTwistPair}
	Let $\mathscr{P}$ be a pants decomposition of $S_0$ and $\alpha,\beta,\beta_1,\beta_2\in\mathscr{P}$ be such that the twist $\tau_\alpha$ is defined using $\beta_1$ and $\beta_2$, with $\beta_1$ to the left of $\alpha$ and $\beta_2$ to the right. We lift $\alpha,\beta,\beta_1,\beta_2$ respectively to the axes $(t,u),(v,w),(a,b),(c,d)$. Denote by $A\in\Gamma_0$ (resp. $B\in\Gamma_0$) the hyperbolic translation along $(t,u)$ (resp. $(v,w)$) of length $\ell_\alpha$ (resp. $\ell_\beta$).
	\begin{enumerate}[label=\textup{(\roman*)}]
		\item\label{S4:Prop:LenTwistPair:Item1} If $\alpha$ is not a self-neighbor, we have:
		\begin{align*}
			g_\WP(\nabla\tau_\alpha,\nabla\ell_\alpha) = \frac{\tau_\alpha}{2\pi} & + \frac{1}{4\pi} \sum_{\substack{\gamma\in\Gamma_0/\langle A\rangle \\ \gamma\neq\Id}}\begin{aligned}[t]
				\bigg(S([\gamma t:t:a:\gamma u]) & + S([\gamma t:t:b:\gamma u]) \\
				- & S([\gamma t:u:a:\gamma u]) - S([\gamma t:u:b:\gamma u])\bigg)
			\end{aligned} \\
		& - \frac{1}{4\pi}\sum_{\substack{\gamma\in\Gamma_0/\langle A\rangle \\
			\gamma\neq\Id}}\begin{aligned}[t]
				\bigg(S([\gamma t:t:c:\gamma u]) & + S([\gamma t:t:d:\gamma u]) \\
			- & S([\gamma t:u:c:\gamma u]) - S([\gamma t:u:d:\gamma u])\bigg).
			\end{aligned}
		\end{align*}
		\item\label{S4:Prop:LenTwistPair:Item2} If $\alpha$ is a self-neighbor, there exist $\gamma_1,\gamma_2\in\Gamma_0$ such that $\gamma_1\cdot(t,u)=(a,b)$ and $\gamma_2\cdot(t,u)=(c,d)$, and we have:
		\begin{align*}
			g_\WP(\nabla\tau_\alpha,\nabla\ell_\alpha) = \frac{\tau_\alpha}{2\pi} & + \frac{1}{4\pi} \sum_{\substack{\gamma\in\Gamma_0/\langle A\rangle \\ \gamma\neq\Id,\gamma_1}}\begin{aligned}[t]
				\bigg(S([\gamma t:t:a:\gamma u]) & + S([\gamma t:t:b:\gamma u]) \\
				- & S([\gamma t:u:a:\gamma u]) - S([\gamma t:u:b:\gamma u])\bigg)
			\end{aligned} \\
		& - \frac{1}{4\pi}\sum_{\substack{\gamma\in\Gamma_0/\langle A\rangle \\
			\gamma\neq\Id,\gamma_2}}\begin{aligned}[t]
				\bigg(S([\gamma t:t:c:\gamma u]) & + S([\gamma t:t:d:\gamma u]) \\
			- & S([\gamma t:u:c:\gamma u]) - S([\gamma t:u:d:\gamma u])\bigg).
			\end{aligned}
		\end{align*}		
		\item\label{S4:Prop:LenTwistPair:Item3} If $\beta\notin\{\alpha,\beta_1,\beta_2\}$, we have:
		\begin{align*}
			g_\WP(\nabla\tau_\alpha,\nabla\ell_\beta) = & \frac{1}{4\pi}\sum_{\gamma\in\Gamma_0/\langle B\rangle}\begin{aligned}[t]
				\bigg(S([\gamma v:t:a:\gamma w]) & + S([\gamma v:t:b:\gamma w]) \\
				- & S([\gamma v:u:a:\gamma w]) - S([\gamma v:u:b:\gamma w])\bigg)
			\end{aligned} \\
			& - \frac{1}{4\pi}\sum_{\gamma\in\Gamma_0/\langle B\rangle}\begin{aligned}[t]
				\bigg(S([\gamma v:t:c:\gamma w]) + & S([\gamma v:t:d:\gamma w]) \\
				- & S([\gamma v:u:c:\gamma w]) - S([\gamma v:u:d:\gamma w])\bigg).
			\end{aligned}
		\end{align*}
		\item\label{S4:Prop:LenTwistPair:Item4} If $\beta=\beta_1$, we take $(v,w)=(a,b)$ and we have:
		\begin{align*}
			g_\WP(\nabla\tau_\alpha,\nabla\ell_\beta) = & \frac{1}{4\pi}\sum_{\substack{\gamma\in\Gamma_0/\langle B\rangle \\ \gamma\neq\Id}}\begin{aligned}[t]
				\bigg(S([\gamma a:t:a:\gamma b]) & + S([\gamma a:t:b:\gamma b]) \\
				- & S([\gamma a:u:a:\gamma b]) - S([\gamma a:u:b:\gamma b])\bigg)
			\end{aligned} \\
		& - \frac{1}{4\pi}\sum_{\gamma\in\Gamma_0/\langle B\rangle}\begin{aligned}[t]
				\bigg(S([\gamma a:t:c:\gamma b]) & + S([\gamma a:t:d:\gamma b]) \\
			- & S([\gamma a:u:c:\gamma b]) - S([\gamma a:u:d:\gamma b])\bigg).
			\end{aligned}
		\end{align*}
		\item\label{S4:Prop:LenTwistPair:Item5} If $\alpha$ is a self-coneighbor and $\beta=\beta_1=\beta_2$, we take $(v,w)=(a,b)$, in which case there exists $\gamma_0\in\Gamma_0$ such that $\gamma_0\cdot(a,b)=(c,d)$ and we have:
		\begin{align*}
			g_\WP(\nabla\tau_\alpha,\nabla\ell_\beta) = & \frac{1}{4\pi}\sum_{\substack{\gamma\in\Gamma_0/\langle B\rangle \\ \gamma\neq\Id}}\begin{aligned}[t]
				\bigg(S([\gamma a:t:a:\gamma b]) & + S([\gamma a:t:b:\gamma b]) \\
				- & S([\gamma a:u:a:\gamma b]) - S([\gamma a:u:b:\gamma b])\bigg)
			\end{aligned} \\
		& - \frac{1}{4\pi}\sum_{\substack{\gamma\in\Gamma_0/\langle B\rangle \\ \gamma\neq\gamma_0}}\begin{aligned}[t]
				\bigg(S([\gamma a:t:c:\gamma b]) & + S([\gamma a:t:d:\gamma b]) \\
			- & S([\gamma a:u:c:\gamma b]) - S([\gamma a:u:d:\gamma b])\bigg).
			\end{aligned}
		\end{align*}
	\end{enumerate}
\end{Prop}

\begin{proof}
	\ref{S4:Prop:LenTwistPair:Item1} Given any $s\in\mathbf{R}\backslash(\Gamma_0\cdot\{t,u,a,b,c,d\})$, we have:
	\begin{align}
		\nonumber g_\WP(\nabla\tau_\alpha,\nabla\ell_\alpha) = & g_\WP\bigg(\frac{\lambda_\mathbf{H}^{-2}}{2}\Big(\bar{\Theta k(t,u,a,c)}+\bar{\Theta k(t,u,b,d)}\Big),\lambda_\mathbf{H}^{-2}\bar{\Theta k(t,u,As,s)}\bigg) \\
		\nonumber = & \sum_{\gamma\in\Gamma_0}\Re\iint_\mathbf{H}y^2\Big(\bar{k(t,u,a,c)(z)}+\bar{k(t,u,b,d)(z)}\Big)k(\gamma t,\gamma u,\gamma As,\gamma s)(z)\d x\d y \\
		\label{S4:Prop:LenTwistPair:Demo1} = & \sum_{n\in\mathbf{Z}}\sum_{\gamma\in\Gamma_0/\langle A\rangle}\Re\iint_\mathbf{H}y^2\Big(\bar{k(t,u,a,c)(z)}+\bar{k(t,u,b,d)(z)}\Big)k(\gamma t,\gamma u,\gamma A^{n+1}s,\gamma A^ns)(z)\d x\d y.
	\end{align}
	We split the sum (\ref{S4:Prop:LenTwistPair:Demo1}) into the term corresponding to $\gamma=\Id$ and the terms corresponding to $\gamma\neq\Id$. According to Lemma \ref{S4:Lem:CompIntK}.\ref{S4:Lem:CompIntK:item3}, the term corresponding to $\gamma=\Id$ contributes to the pairing with:
	\begin{align*}
		\frac{1}{8\pi}\sum_{n\in\mathbf{Z}}\bigg( & 2\log\big|[c:a:A^{n+1}s:A^ns]\big| \\
		& - S([A^{n+1}s:a:u:t]) + S([A^{n+1}s:c:u:t])-S([A^{n+1}s:a:t:u]) + S([A^{n+1}s:c:t:u]) \\
		& + S([A^ns:a:u:t]) - S([A^ns:c:u:t]) + S([A^ns:a:t:u]) - S([A^ns:c:t:u])\bigg) \\
		+ \frac{1}{8\pi}\sum_{n\in\mathbf{Z}}\bigg( & 2\log\big|[d:b:A^{n+1}s:A^ns]\big| \\
		& - S([A^{n+1}s:b:u:t]) + S([A^{n+1}s:d:u:t])-S([A^{n+1}s:b:t:u]) + S([A^{n+1}s:d:t:u]) \\
		& + S([A^ns:b:u:t]) - S([A^ns:d:u:t]) + S([A^ns:b:t:u]) - S([A^ns:d:t:u])\bigg).
	\end{align*}
	Since the pairs $(a,c)$ and $(b,d)$ have symmetric roles, let us only make the computations for the terms involving $a$ and $c$. First, by telescoping we have:
	\begin{align*}
		\frac{1}{4\pi}\sum_{n\in\mathbf{Z}}\log\big|[c:a:A^{n+1}s:A^ns]\big| = & \frac{1}{4\pi}\lim_{n\to+\infty}\log\bigg|\frac{(c-A^{n+1}s)(a-A^{-n}s)}{(c-A^{-n}s)(a-A^{n+1}s)}\bigg|\\
		= & \frac{1}{4\pi}\log\big|[c:a:u:t]\big| \\
		= & \frac{1}{4\pi}\log\big|[t:u:a:c]\big|.
	\end{align*}
	Next we have:
	\begin{align*}
		\sum_{n=-N}^N\bigg( & - S([A^{n+1}s:a:u:t]) + S([A^{n+1}s:c:u:t])-S([A^{n+1}s:a:t:u]) + S([A^{n+1}s:c:t:u]) \\
		& + S([A^ns:a:u:t]) - S([A^ns:c:u:t]) + S([A^ns:a:t:u]) - S([A^ns:c:t:u])\bigg) \\
		= & - S([A^{N+1}s:a:u:t]) + S([A^{N+1}s:c:u:t])-S([A^{N+1}s:a:t:u]) + S([A^{N+1}s:c:t:u]) \\
		& + S([A^{-N}s:a:u:t]) - S([A^{-N}s:c:u:t]) + S([A^{-N}s:a:t:u]) - S([A^{-N}s:c:t:u]).
	\end{align*}
	Half of the cross ratios involved in this expression tend to $\infty$ when $N\to+\infty$ and the other half tend to 0. Since:
	\begin{align}
		\label{S4:Prop:LenTwistPair:Demo2} S(r) = & \underset{r\to\infty}{o}(1)\\
		\nonumber S(r) = & -\log|r|-2 + \underset{r\to0}{o}(1),
	\end{align}
	we only need to take into account the cross ratios tending to 0. We have:
	\begin{align*}
		- S([A^{N+1}s:a:u:t]) + & S([A^{N+1}s:c:u:t]) + S([A^{-N}s:a:t:u]) - S([A^{-N}s:c:t:u]) \\
		& = \log\bigg|\frac{[A^{n+1}s:a:u:t]\times[A^{-N}s:c:t:u]}{[A^{-N}s:c:u:t]\times[A^{-N}s:a:t:u]}\bigg|+\underset{N\to+\infty}{o}(1) \\
		& = \underset{N\to+\infty}{o}(1).
	\end{align*}
	Exchanging $(a,c)$ for $(b,d)$, we deduce that the term corresponding to $\gamma=\Id$ in the sum (\ref{S4:Prop:LenTwistPair:Demo1}) contributes with:
	\[
		\frac{1}{4\pi}\Big(\log\big|[t:u:a:c]\big|+\log\big|[t:u:b:d]\big|\Big) = \frac{\tau_\alpha}{2\pi}.
	\]
	Let us now compute the contribution of the terms corresponding to $\gamma\in\Gamma_0/\langle A\rangle,\gamma\neq \Id$. Once again it is enough to compute only the terms involving $a$ and $c$. Using Lemma \ref{S4:Lem:CompIntK}.\ref{S4:Lem:CompIntK:item1} we have:
	\begin{align*}
		8\pi & \sum_{n=-N}^N\Re\iint_\mathbf{H}y^2 \bar{k(t,u,a,c)(z)}k(\gamma t,\gamma u,\gamma A^{n+1}s,\gamma A^ns)(z)\d x\d y \\
		= & S([\gamma t:t:a:\gamma A^{N+1} s]) - S([\gamma t:t:a:\gamma A^{-N}s]) - S([\gamma t:t:c:\gamma A^{N+1}s]) + S([\gamma t:t:c:\gamma A^{-N}s]) \\
		& - S([\gamma t:u:a:\gamma A^{N+1} s]) + S([\gamma t:u:a:\gamma A^{-N}s]) + S([\gamma t:u:c:\gamma A^{N+1}s]) - S([\gamma t:u:c:\gamma A^{-N}s]) \\
		& - S([\gamma u:t:a:\gamma A^{N+1} s]) + S([\gamma u:t:a:\gamma A^{-N}s]) + S([\gamma u:t:c:\gamma A^{N+1}s]) - S([\gamma u:t:c:\gamma A^{-N}s]) \\
		& + S([\gamma u:u:a:\gamma A^{N+1} s]) - S([\gamma u:u:a:\gamma A^{-N}s]) - S([\gamma u:u:c:\gamma A^{N+1}s]) + S([\gamma u:u:c:\gamma A^{-N}s]).
	\end{align*}
	Using (\ref{S4:Prop:LenTwistPair:Demo2}) and the fact that $S(1-r)=S(r)$ we have:
	\begin{align*}
		\sum_{n\in\mathbf{Z}}\Re\iint_\mathbf{H}y^2 &  \bar{k(t,u,a,c)(z)}k(\gamma t,\gamma u,\gamma A^{n+1}s,\gamma A^ns)(z)\d x\d y \\
		= & \frac{1}{4\pi}\bigg(S([\gamma t:t:a:\gamma u]) - S([\gamma t:t:c:\gamma u]) - S([\gamma t:u:a:\gamma u]) + S([\gamma t:u:c:\gamma u])\bigg).
	\end{align*}
	Adding all the contributions, we obtain the conclusion.\\
	We repeat the same method to compute $g_\WP(\nabla\tau_\alpha,\nabla\ell_\beta)$ in the other cases.
\end{proof}

Let us reformulate Proposition \ref{S4:Prop:LenTwistPair} in terms of the geometry of the surface $S_0$. Given two geodesic arcs $c_1,c_2$ of $S_0$, recall that we denote by $C(c_1,c_2)$ the set of common perpendicular geodesic arcs between $c_1$ and $c_2$. If $\mathscr{P}$ is a pants decomposition of $S_0$ and $\alpha\in\mathscr{P}$, let $P_1$ and $P_2$ denote the pairs of pants respectively to the left and to the right of $\alpha$. Let $\beta_1\in\mathscr{P}$ (resp. $\beta_2\in\mathscr{P}$) be the boundary of $P_1$ (resp. of $P_2$) used to define the twist $\tau_\alpha$. We denote by $\sigma(\beta_1,\alpha)$ the simple (non closed) geodesic contained inside $P_1$ which asymptotically winds around $\beta_1$ at time $-\infty$ and around $\alpha$ at time $+\infty$. With the notations of Theorem \ref{S4:Theo:LenTwistPair}, the geodesic $\sigma(\beta_1,\alpha)$ would be lifted to the axis $(a,u)$. We define similarly the geodesics $\sigma(\beta_i^{\pm1},\alpha^{\pm})$ for $i\in\{1,2\}$ (e.g. the geodesic $\sigma(\beta^{-1},\alpha_1^{-1})$ lifts to $(b,t)$, $\sigma(\beta_2^{-1},\alpha)$ lifts to $(d,u)$ and so on).

\begin{Rem}
	We have $\sigma(\alpha,\beta_1) = \sigma(\beta_1^{-1},\alpha^{-1})^{-1}$.
\end{Rem}

\begin{Theo}[Twist-length gradient pairing]\label{S4:Theo:LenTwistPair}
	With the same notations as above, we have:
	\[
		g_\WP(\nabla\tau_\alpha,\nabla\ell_\beta) = \delta_{\alpha\beta}\frac{\tau_\alpha}{2\pi} - \frac{1}{4\pi} \sum_{\varepsilon,\varepsilon'}\varepsilon\bigg(\sum_{c_1}R(\cosh\ell_{c_1})-\sum_{c_2}R(\cosh\ell_{c_2})\bigg),
	\]
	where $\delta_{\alpha\beta}$ is the Kronecker symbol and the sums are made over $\varepsilon,\varepsilon'\in\{-1,1\}$, $c_1\in C(\beta,\sigma(\beta_1^{\varepsilon'},\alpha^\varepsilon))$ and $c_2\in C(\beta,\sigma(\beta_2^{\varepsilon'},\alpha^\varepsilon))$.
\end{Theo}

\subsection{Twist-twist gradient pairing}

When computing the pairing $g_\WP(\nabla\tau_\alpha,\nabla\tau_{\alpha'})$ we obtain a expression similar to the one from Theorem \ref{S4:Theo:LenTwistPair}. The formula for the twist-twist gradient pairing is more involved than the twist-length one, however the computation yielding it is more direct as we do not need to consider telescopic sums nor to study the asymptotic behavior of the function $S$. The counterpart is that we have to deal with many different configurations of curves.

The 21 different possible relative positions between $\alpha$ and $\alpha'$ we enumerate in Appendix \ref{AppA} yield different computations for the pairing $g_\WP(\nabla\tau_\alpha,\nabla\tau_{\alpha'})$. Fortunately, by changing the choice of the common perpendiculars we use to define the twist along a curve $\alpha$, we add a multiple of $\frac{\ell_\alpha}{2}$ to $\tau_\alpha$ on the one hand, and on the other hand we can deal with several configurations at the same time. In the end we can reduce the number of cases to deal with to 6:

\begin{itemize}[label=$\bullet$]
	\item If $\alpha$ and $\alpha'$ are in the same configurations as in Figures \ref{AppA:Fig:NonNeiConei:SubfigA} or \ref{AppA:Fig:NonNeiConei:SubfigB}, we can change the choice of common perpendiculars so that $\alpha$ and $\alpha'$ are neither neighbors nor coneighbors;
	\item if $\alpha$ and $\alpha'$ are in the same configurations as in Figures \ref{AppA:Fig:NeiNonConei:SubfigA}, \ref{AppA:Fig:NeiConei:SubfigA}, \ref{AppA:Fig:NeiConei:SubfigB}, \ref{AppA:Fig:NeiConei:SubfigC}, \ref{AppA:Fig:NonNeiConei:SubfigC}, \ref{AppA:Fig:NonNeiConei:SubfigD} or \ref{AppA:Fig:NonNeiConei:SubfigE}, we can change the choice of common perpendiculars so that $\alpha$ and $\alpha'$ are in the same configuration as in Figure \ref{AppA:Fig:NeiNonConei:SubfigB};
	\item if $\alpha$ and $\alpha'$ are in the same configurations as in Figures \ref{AppA:Fig:NeiNonConei:SubfigC}, \ref{AppA:Fig:NeiNonConei:SubfigD}, \ref{AppA:Fig:NeiNonConei:SubfigE}, \ref{AppA:Fig:NeiNonConei:SubfigF}, \ref{AppA:Fig:NeiConei:SubfigD}, \ref{AppA:Fig:NeiConei:SubfigE}, \ref{AppA:Fig:NeiConei:SubfigG}, \ref{AppA:Fig:NeiConei:SubfigH} or \ref{AppA:Fig:NonNeiConei:SubfigG}, we can change the choice of common perpendiculars so that $\alpha$ and $\alpha'$ are in the same configuration as in Figure \ref{AppA:Fig:NonNeiConei:SubfigF};
	\item the case of curves $\alpha$ and $\alpha'$ that are neighbors and coneighbors with same configuration as in Figure \ref{AppA:Fig:NeiConei:SubfigF} has to be dealt with separately;
	\item if $\alpha$ is a self-coneighbor we can change the choice of common perpendiculars so that $\alpha$ is not a self-coneighbor;
	\item the case of self-neighbor curves has to be dealt with separately.
\end{itemize}

It follows that if $\alpha,\alpha'\in\mathscr{P}$, there exist $n_{\alpha,\alpha'},m_{\alpha,\alpha'}\in\mathbf{Z}$ such that:
\[
	g_\WP(\nabla\tau_\alpha,\nabla\tau_{\alpha'}) = g_\WP\Big(\nabla\widetilde{\tau}_\alpha+\frac{n_{\alpha,\alpha'}}{2}\nabla\ell_\alpha,\nabla\widetilde{\tau}_{\alpha'}+\frac{m_{\alpha,\alpha'}}{2}\nabla\ell_{\alpha'}\Big),
\]
where $\widetilde{\tau}_\alpha$ and $\widetilde{\tau}_{\alpha'}$ are the twists computed using common perpendiculars which make $\alpha$ and $\alpha'$ in one of the configurations mentioned above.

Let us first introduce the quantities involved in the different possible expressions of the pairing $g_\WP(\nabla\tau_\alpha,\nabla\tau_{\alpha'})$.

Let $\mathscr{P}$ be a pants decomposition of $S_0$ and $\alpha,\alpha',\beta_1,\beta_2,\beta_1',\beta_2'\in\mathscr{P}$ be such that $\tau_\alpha$ (resp. $\tau_{\alpha'}$ is determined with $\beta_1$ and $\beta_2$ (resp. with $\beta_1'$ and $\beta_2'$) with $\beta_1$ to the left of $\alpha$ and $\beta_2$ to the right (resp. $\beta_1'$ to the left of $\alpha'$ and $\beta_2'$ to the right). We denote:
\[
	L(\alpha,\alpha') = \sum_{\varepsilon,\varepsilon',\varepsilon_1,\varepsilon_2}\varepsilon\varepsilon'\bigg(\sum_{c_{11}}R(\cosh\ell_{c_{11}}) + \sum_{c_{22}}R(\cosh\ell_{c_{22}}) - \sum_{c_{12}}R(\cosh(\ell_{c_{12}}) - \sum_{c_{21}}R(\cosh\ell_{c_{21}})\bigg),
\]
where the sums are made over $\varepsilon,\varepsilon',\varepsilon_1,\varepsilon_2\in\{-1,1\}$, and $c_{ij}\in C(\sigma(\beta_i^{\varepsilon_1},\alpha^\varepsilon),\sigma(\beta_j^{\prime\varepsilon_2},\alpha^{\prime\varepsilon'}))$ for $i,j\in\{1,2\}$. We also denote:
\[
	A(\alpha,\alpha') = \sum_{\varepsilon,\varepsilon',\varepsilon_1,\varepsilon_2}\varepsilon\varepsilon'\bigg(\sum_{\theta_{11}}R(\cos\theta_{11}) + \sum_{\theta_{22}}R(\cos\theta_{22}) - \sum_{\theta_{12}}R(\cos\theta_{12}) - \sum_{\theta_{21}}R(\cos\theta_{21})\bigg),
\]
where the sums are over $\varepsilon,\varepsilon',\varepsilon_1,\varepsilon_2\in\{-1,1\}$, and the $\theta_{ij}$'s are the angles at the intersections between $\sigma(\beta_i^{\varepsilon_1},\alpha^\varepsilon)$ and $\sigma(\beta_j^{\prime\varepsilon_2},\alpha^{\prime\varepsilon'})$.

We denote $T(\alpha,\alpha')=L(\alpha,\alpha)+A(\alpha,\alpha')$ the \emph{regular part of $g_\WP(\nabla\tau_\alpha,\nabla\tau_{\alpha'})$}. We will call $L(\alpha,\alpha')$ the \emph{length contribution} and $A(\alpha,\alpha')$ the \emph{angle contribution}.

\begin{Rem}
	If the pairs of pants bounded by $\alpha$ and $\alpha'$ are disjoint, we have no angle contribution, i.e. $T(\alpha,\alpha')=L(\alpha,\alpha')$.
\end{Rem}

Let $\alpha,\alpha',\beta\in\mathscr{P}$.

\begin{itemize}[label=$\bullet$]
	\item If $\alpha,\alpha'$ and $\beta$ are the boundaries of a same pair of pants $P\subset S_0\backslash\mathscr{P}$ with $P$ to the right of $\alpha$ and to the left of $\alpha'$, we denote by $c_0$ the shortest common perpendicular geodesic arc between $\alpha$ and $\alpha'$ contained in $P$, and:
	\begin{equation}\label{S4:Eq:DefD1}
		D_1(\alpha,\alpha',\beta) = \sum_c \log\bigg(\frac{\cosh(\ell_c)+1}{\cosh(\ell_c)-1}\bigg),
	\end{equation}
	where the sum enumerates the common perpendicular geodesic arcs $c$ between $\alpha$ and $\alpha'$ obtained from $c_0$ by doing turns around $\beta$. More precisely, if we lift $\alpha,\alpha'$ and $\beta$ to axes of $\mathbf{H}$ $(t,u),(v,w)$ and $(a,b)$ respectively and if we denote by $B\in\Gamma_0$ the hyperbolic translation along the axis $(a,b)$ of length $\ell_\beta$, the sum ranges over the common perpendiculars between $(t,u)$ and $B^n\cdot(v,w)$ for $n\in\mathbf{Z}$.
	\item If $\beta$ is a common boundary of pairs of pants $P,P'\subset S_0\backslash\mathscr{P}$ bounded by $\alpha$ and $\alpha'$ respectively, with $P$ to the right of $\alpha$ and $P'$ to the left of $\alpha'$, we denote by $c_0$ the shortest common perpendicular geodesic arc between $\alpha$ and $\alpha'$ contained in $P\cup P'$, joining the right side of $\alpha$ to the left side of $\alpha'$, intersecting $\beta$ exactly once. Let:
	\begin{equation}\label{S4:Eq:DefD2}
		D_2(\alpha,\alpha',\beta) = \sum_c \log\bigg(\frac{\cosh(\ell_c)+1}{\cosh(\ell_c)-1}\bigg),
	\end{equation}
	where the sum enumerates the common perpendicular geodesic arcs $c$ between $\alpha$ and $\alpha'$ obtained from $c_0$ by applying Dehn twists along $\beta$. Similarly to the definition of $D_1$, with the same notations as above, the sum ranges over the common perpendicular geodesic arcs between $(t,u)$ and $B^n\cdot(v,w)$ for $n\in\mathbf{Z}$ (the difference with the previous case is that here $(t,u)$ and $B^n\cdot(v,w)$ are on different sides of $(a,b)$, whereas in the definition of $D_1$ they are on the same side).
\end{itemize}

Recall that in Section \ref{S2} we defined the distances $\delta$ and $\delta^*$ as:
\begin{align*}
	\cosh\delta = & 1-2[t:u:a:c] \\
	\cosh\delta^* = & 1-2[t:u:b:d].
\end{align*}
We also defined for $n\in\mathbf{Z}$:
\begin{align*}
	\cosh\delta_n = & 1-2[t:u:A^na:c] \\
	\cosh\delta_n^* = & 1-2[t:u:A^nb:d].
\end{align*}
We now define $\widetilde{\delta}_n$ and $\widetilde{\delta}_n^*$ as:
\begin{align*}
	\cosh\widetilde{\delta}_n = & 1-2[t:u:A^nb:c] \\
	\cosh\widetilde{\delta}_n^* = & 1-2[t:u:A^na:d].
\end{align*}
Since $a$ and $b$ (or equivalently $c$ and $d$) have a symmetric role in Lemma \ref{S2:Lem:TwistCR} (and therefore in the expression (\ref{S2:Eq:AltExpTwist})), we have:
\[
	n\tau_\alpha=\log\sinh\Big(\frac{\widetilde{\delta}_n}{2}\Big)+\log\sinh\Big(\frac{\widetilde{\delta}_n^*}{2}\Big).
\]

Let:
\[
	\rho:x\mapsto\log(1-x^2),
\]
and:
\begin{align*}
	U(\alpha) = & 4\log\cosh\Big(\frac{\delta}{2}\Big)+4\log\cosh\Big(\frac{\delta^*}{2}\Big) - 2\sum_{n\in\mathbf{Z}}\rho\bigg(\frac{\cosh(\frac{\delta}{2})\cosh(\frac{\delta^*}{2})}{\cosh(\frac{\widetilde{\delta}_n}{2})\cosh(\frac{\widetilde{\delta}_{-n}}{2})}\bigg) \\
	& - \sum_{n\neq0}\bigg[\rho\bigg(\frac{\cosh^2(\frac{\delta}{2})}{\cosh(\frac{\delta_n}{2})\cosh(\frac{\delta_{-n}}{2})}\bigg)+\rho\bigg(\frac{\cosh^2(\frac{\delta^*}{2})}{\cosh(\frac{\delta_n^*}{2})\cosh(\frac{\delta_{-n}^*}{2})}\bigg)\bigg].
\end{align*}

\begin{Theo}[Twist-twist gradient paring]\label{S4:Theo:TwistTwistPairing}
	We use the same notations as above.
	\begin{enumerate}[label=\textup{(\roman*)}]
		\item\label{S4:Theo:TwistTwistPairing:Item1} If $\alpha$ and $\alpha'$ are neither neighbors nor self-coneighbors or in the same configuration as in Figure \ref{AppA:Fig:NeiNonConei:SubfigB}, we have:
		\[
			g_\WP(\nabla\tau_\alpha,\nabla\tau_{\alpha'}) = \frac{1}{16\pi}T(\alpha,\alpha').
		\]
		\item\label{S4:Theo:TwistTwistPairing:Item2} If $\alpha$ and $\alpha'$ are in the same configuration as in Figure \ref{AppA:Fig:NonNeiConei:SubfigF}, we have:
		\[
			g_\WP(\nabla\tau_\alpha,\nabla\tau_{\alpha'}) = \frac{1}{16\pi}\big(T(\alpha,\alpha')-2D_1(\alpha^{-1},\alpha^{\prime-1},\beta_1)-2D_1(\alpha,\alpha',\beta_2)\big).
		\]
		\item\label{S4:Theo:TwistTwistPairing:Item3} If $\alpha$ and $\alpha'$ are in the same configuration as in Figure \ref{AppA:Fig:NeiConei:SubfigF}, we have:
		\[
			g_\WP(\nabla\tau_\alpha,\nabla\tau_{\alpha'}) = \frac{1}{16\pi}\big(T(\alpha,\alpha')-2D_1(\alpha^{-1},\alpha',\alpha)-2D_2(\alpha,\alpha',\alpha)\big).
		\]
		\item\label{S4:Theo:TwistTwistPairing:Item4} If $\alpha$ is neither a self-neighbor nor a self coneighbor, we have:
		\[
			g_\WP(\nabla\tau_\alpha,\nabla\tau_\alpha) = \frac{1}{16\pi}\big(T(\alpha,\alpha)+16-4\tau_\alpha+2U(\alpha)-2D_1(\alpha^{-1},\alpha^{-1},\beta_1)-2D_1(\alpha,\alpha,\beta_2)\big).
		\]
		\item\label{S4:Theo:TwistTwistPairing:Item5} If $\alpha$ is a self-neighbor, we have:
		\begin{align*}
			g_\WP(\nabla\tau_\alpha,\nabla\tau_\alpha) = \frac{1}{16\pi}\big( & T(\alpha,\alpha)+16-4\tau_\alpha+2U(\alpha)-4D_2(\alpha,\alpha^{-1},\alpha) \\
			& -2D_1(\alpha^{-1},\alpha^{-1},\alpha)-2D_1(\alpha,\alpha,\alpha)\big).
		\end{align*}
	\end{enumerate}
\end{Theo}

\begin{proof}
	\ref{S4:Theo:TwistTwistPairing:Item1} Let us first assume that $\alpha$ and $\alpha'$ are neither neighbors nor coneighbors. We have:
	\[
		g_\WP(\nabla\tau_\alpha,\nabla\tau_{\alpha'}) = g_\WP\bigg(\frac{\lambda_\mathbf{H}^{-2}}{2}\Big(\bar{\Theta k(t,u,a,c)}+\bar{\Theta k(t,u,b,d)}\Big),\frac{\lambda_\mathbf{H}^{-2}}{2}\Big(\bar{\Theta k(v,w,p,r)}+\bar{\Theta k(v,w,q,s)}\Big)\bigg).
	\]
	Let us focus on the pairing:
	\begin{equation}\label{S4:Theo:TwistTwistPairing:Demo1}
		g_\WP\bigg(\frac{\lambda_\mathbf{H}^{-2}}{2}\bar{\Theta k(t,u,a,c)},\frac{\lambda_\mathbf{H}^{-2}}{2}\bar{\Theta k(v,w,p,r)}\bigg) = \frac{1}{2}\sum_{\gamma\in\Gamma_0}\Re\iint_\mathbf{H}y^2\bar{k(t,u,a,c)(z)}k(\gamma v,\gamma w,\gamma p,\gamma r)(z)\d x\d y.
	\end{equation}
	Since $\alpha,\alpha',\beta_1,\beta_2,\beta_1',\beta_2'$ are all disjoint curves, the endpoints $t,u,a,c$ are distinct from $\gamma v,\gamma w,\gamma p,\gamma r$, for all $\gamma\in\Gamma_0$. Hence we use Lemma \ref{S4:Lem:CompIntK}.\ref{S4:Lem:CompIntK:item1} to compute (\ref{S4:Theo:TwistTwistPairing:Demo1}):
	\begin{align*}
		g_\WP\bigg(\frac{\lambda_\mathbf{H}^{-2}}{2} & \bar{\Theta k(t,u,a,c)},\frac{\lambda_\mathbf{H}^{-2}}{2}\bar{\Theta k(v,w,p,r)}\bigg) \\
		= & \frac{1}{16\pi}\sum_{\gamma\in\Gamma_0}\bigg(\begin{aligned}[t]& S([\gamma v:t:a:\gamma p])-S([\gamma v:t:c:\gamma p])-S([\gamma v:u:a:\gamma p])+S([\gamma v:u:c:\gamma p]) \\
		& -S([\gamma v:t:a:\gamma r])+S([\gamma v:t:c:\gamma r])+S([\gamma v:u:a:\gamma r])-S([\gamma v:u:c:\gamma r]) \\
		& -S([\gamma w:t:a:\gamma p])+S([\gamma w:t:c:\gamma p])+S([\gamma w:u:a:\gamma p])-S([\gamma w:u:c:\gamma p]) \\
		& +S([\gamma w:t:a:\gamma r])-S([\gamma w:t:c:\gamma r])-S([\gamma w:u:a:\gamma r])+S([\gamma w:u:c:\gamma r])\bigg)
		\end{aligned} \\
		= & \frac{1}{16\pi}\sum_{\varepsilon,\varepsilon'}\varepsilon\varepsilon'\bigg(\sum_{c_{11}}R(\cosh\ell_{c_{11}}) + \sum_{c_{22}}R(\cosh\ell_{c_{22}}) - \sum_{c_{12}}R(\cosh(\ell_{c_{12}}) - \sum_{c_{21}}R(\cosh\ell_{c_{22}})\bigg),
	\end{align*}
	where the sums range over $\varepsilon,\varepsilon'\in\{-1,1\}$ and $c_{ij}\in C(\sigma(\beta_i,\alpha^\varepsilon),\sigma(\beta_j',\alpha^{\prime\varepsilon'}))$. The remaining pairings $g_\WP(\frac{\lambda_\mathbf{H}^{-2}}{2}\bar{\Theta k(t,u,a,c)},\frac{\lambda_\mathbf{H}^{-2}}{2}\bar{\Theta k(v,w,q,s)})$ and $g_\WP(\frac{\lambda_\mathbf{H}^{-2}}{2}\bar{\Theta k(t,u,b,d)},\frac{\lambda_\mathbf{H}^{-2}}{2}(\bar{\Theta k(v,w,p,r)}+\bar{\Theta k(v,w,q,s)}))$ provide the other contributions to $\frac{1}{16\pi}L(\alpha,\alpha')$.
	
	If now we assume that $\alpha$ and $\alpha'$ are in the same configuration as in Figure \ref{AppA:Fig:NeiNonConei:SubfigB}, i.e. if we have $\alpha'=\beta_2$, we lift $\alpha'$ to $(c,d)$ and we denote by $B_2\in\Gamma_0$ the hyperbolic translation along the axis $(c,d)$ of length $\ell_{\alpha'}$. The difference with the previous computation is that now the endpoints $t,u,a,b,c,d$ and $\gamma c,\gamma d,\gamma p,\gamma q,\gamma r,\gamma s$ are not distinct for $\gamma\in\langle B_2\rangle$. When computing:
	\[
		\frac{1}{2}\sum_{\gamma\in\Gamma_0}\Re\iint_\mathbf{H}y^2\bar{k(t,u,a,c)(z)}k(\gamma c,\gamma d,\gamma p,\gamma r)(z)\d x\d y,
	\]
	we therefore split the sum into the terms corresponding to $\gamma\in\langle B_2^n\rangle$ and those corresponding to $\gamma\notin\langle B_2^n\rangle$. We deal with the latter the same way as we did in the previous case (however in this case the geodesics $\sigma(\beta_2^{\varepsilon_1},\alpha^\varepsilon)$ and $\sigma(\beta_1^{\prime\varepsilon_2},\alpha^{\prime\varepsilon'})$ are contained into the same pair of pants, hence an angle contribution will appear). Using Lemma \ref{S4:Lem:CompIntK}.\ref{S4:Lem:CompIntK:item2}, we have:
	\begin{align*}
		\frac{1}{2}\sum_{n\in\mathbf{Z}}\Re{} & \iint_\mathbf{H}y^2\bar{k(t,u,a,c)(z)}k(c,d,B_2^np,B_2^nr)(z)\d x\d y \\
		= & -\frac{1}{16\pi}\sum_{n\in\mathbf{Z}}\log\big|[u:t:B_2^np:B_2^nr]\big| \\
		& - \frac{1}{16\pi}\sum_{n\in\mathbf{Z}}\bigg(\begin{aligned}[t]
			& S([B_2^np:t:a:d]) - S([B_2^np:t:c:d]) - S([B_2^np:u:a:d]) + S([B_2^np:u:c:d]) \\
			& - S([B_2^np:t:a:c]) + S([B_2^np:u:a:c]) \\
			& - S([B_2^nr:t:a:d]) + S([B_2^nr:t:c:d]) + S([B_2^nr:u:a:d]) - S([B_2^nr:u:c:d]) \\
			& + S([B_2^nr:t:a:c]) - S([B_2^nr:u:a:c]) \bigg).
		\end{aligned}
	\end{align*}
	The last sum will contribute to the regular part $T(\alpha,\alpha')$, and the first one will cancel with the analogous term coming from the pairing $g_\WP(\frac{\lambda_\mathbf{H}^{-2}}{2}\bar{\Theta k(t,u,b,d)},\frac{\lambda_\mathbf{H}^{-2}}{2}\bar{\Theta k(c,d,p,r)})$. This is how we obtain the conclusion in this case.
	\\
	\ref{S4:Theo:TwistTwistPairing:Item2} Since $\beta_1=\beta_2'$ and $\beta_2=\beta_1'$, we can lift $\beta_1'$ and $\beta_2$ to the same axis $(c,d)$, and there exists $\gamma_0\in\Gamma_0$ such that $\gamma_0\cdot(r,s)=(a,b)$. When denoting by $B_1\in\Gamma_0$ the hyperbolic translation along the axis $(a,b)$ of length $\ell_{\beta_1}$, we therefore have:
	\[
		\{\gamma\in\Gamma_0|\gamma\cdot(r,s)=(a,b)\}=\langle B_1\rangle\gamma_0.
	\]
	Hence, similarly to the case of geodesics in same position as in Figure \ref{AppA:Fig:NeiNonConei:SubfigB}, the endpoints $t,u,a,c$ and $\gamma v,\gamma w,\gamma c,\gamma r$ in the sum (\ref{S4:Theo:TwistTwistPairing:Demo1}) may not be distinct. Let $B_2\in\Gamma_0$ be the hyperbolic translation along the axis $(c,d)$ of length $\ell_{\beta_2}$. We have:
	\begin{align}
		\nonumber g_\WP\bigg(\frac{\lambda_\mathbf{H}^{-2}}{2} & \bar{\Theta k(t,u,a,c)},\frac{\lambda_\mathbf{H}^{-2}}{2}\bar{\Theta k(v,w,c,r)}\bigg) \\
		\label{S4:Theo:TwistTwistPairing:Demo2} = & \frac{1}{2}\sum_{n\in\mathbf{Z}}\Re\iint_\mathbf{H}y^2\bar{k(t,u,a,c)(z)}k(B_2^nv,B_2^nw,c,B_2^nr)(z)\d x\d y \\
		\label{S4:Theo:TwistTwistPairing:Demo3} & + \frac{1}{2}\sum_{n\in\mathbf{Z}}\Re\iint_\mathbf{H}y^2\bar{\Theta k(t,u,a,c)(z)}k(B_1^n\gamma_0v,B_1^n\gamma_0w,B_1^n\gamma_0 c,a)(z)\d x\d y \\
		\label{S4:Theo:TwistTwistPairing:Demo4} & + \frac{1}{2}\sum_\gamma\Re\iint_\mathbf{H}y^2\bar{k(t,u,a,c)(z)}k(\gamma v,\gamma w,\gamma c,\gamma r)(z)\d x\d y,
	\end{align}
	where the sum (\ref{S4:Theo:TwistTwistPairing:Demo4}) ranges over $\gamma\notin\langle B_2\rangle\cup \langle B_1\rangle\gamma_0$. This sum contributes to:
	\begin{align}
		\label{S4:Theo:TwistTwistPairing:Demo5}& \sum_{\varepsilon,\varepsilon'}\varepsilon\varepsilon'\bigg(\sum_{c_{11}}R(\cosh\ell_{c_{11}}) + \sum_{c_{22}}R(\cosh\ell_{c_{22}}) - \sum_{c_{12}}R(\cosh(\ell_{c_{12}}) - \sum_{c_{21}}R(\cosh\ell_{c_{21}})\bigg) \\
		\label{S4:Theo:TwistTwistPairing:Demo6}& + \sum_{\varepsilon,\varepsilon'}\varepsilon\varepsilon'\bigg(\sum_{\theta_{11}}R(\cos\theta_{11}) + \sum_{\theta_{22}}R(\cos\theta_{22}) - \sum_{\theta_{12}}R(\cos\theta_{12}) - \sum_{\theta_{21}}R(\cos\theta_{21})\bigg),
	\end{align}
	where the sums are over $\varepsilon,\varepsilon'\in\{-1,1\}$ and over the common perpendicular geodesic arcs $c_{ij}$ and over the angles $\theta_{ij}$ at the intersections between $\sigma(\beta_i,\alpha^\varepsilon)$ and $\sigma(\beta_j',\alpha^{\prime\varepsilon'})$.
	
	We use Lemma \ref{S4:Lem:CompIntK}.\ref{S4:Lem:CompIntK:item2} to compute (\ref{S4:Theo:TwistTwistPairing:Demo2}) and (\ref{S4:Theo:TwistTwistPairing:Demo3}). First, in addition to the contribution to (\ref{S4:Theo:TwistTwistPairing:Demo5}) and (\ref{S4:Theo:TwistTwistPairing:Demo6}), the sum (\ref{S4:Theo:TwistTwistPairing:Demo2}) adds:
	\[
		-\frac{1}{16\pi}\sum_{n\in\mathbf{Z}}\log\big|[u:t:B_2^nv:B_2^nw]\big| = -\frac{1}{16\pi}\sum_{n\in\mathbf{Z}}\log\bigg|\frac{r_n}{r_n-1}\bigg|,
	\]
	where $r_n=[t:B_2^nv:B_2^nw:u]$. Using our positivity criterion for (\ref{S2:Eq:CRDist}), we have $2r_n-1>0$, hence:
	\[
		\sum_{n\in\mathbf{Z}}\log\bigg|\frac{r_n}{r_n-1}\bigg| = D_1(\alpha,\alpha',\beta_2).
	\]
	Finally, in addition to the last contributions to (\ref{S4:Theo:TwistTwistPairing:Demo5}) and (\ref{S4:Theo:TwistTwistPairing:Demo6}), the sum (\ref{S4:Theo:TwistTwistPairing:Demo3}) adds:
	\[
		-\frac{1}{16\pi}\sum_{n\in\mathbf{Z}}\log\big|[u:t:\gamma_0B_2^{\prime n}v:\gamma_0B_2^{\prime n}w]\big| = -\frac{1}{16\pi}\sum_{n\in\mathbf{Z}}\log\bigg|\frac{r_n'}{r_n'-1}\bigg|,
	\]
	where $r_n'=[u:B_1^n\gamma_0w:B_1^n\gamma_0v:t]$. By repeating the same argument as above, we have:
	\[
		\sum_{n\in\mathbf{Z}}\log\bigg|\frac{r_n'}{r_n'-1}\bigg| = D_1(\alpha^{-1},\alpha^{\prime-1},\beta_1).
	\]
	We conclude with the same computations with the other pairings.
	\\
	\ref{S4:Theo:TwistTwistPairing:Item3} In this case we have $\alpha=\beta_1=\beta_2=\beta_1'$, hence we lift $\beta_2$ and $\beta_1'$ to the same axis $(c,d)$, and there exist $\gamma_1,\gamma_2,\gamma_0=\gamma_1\gamma_2^{-1}\in\Gamma_0$ such that $\gamma_1\cdot(t,u)=(a,b),\gamma_2\cdot(t,u)=(c,d),\gamma_0\cdot(c,d)=(a,b)$. Similarly to the previous case some of the endpoints $t,u,a,b,c,d$ and $\gamma v,\gamma w,\gamma c,\gamma d,\gamma r,\gamma s$ may not be distinct for special values of $\gamma\in\Gamma_0$. Let $B_1,B_2\in\Gamma_0$ be the hyperbolic translations of length $\ell_\alpha$ along the axes $(a,b)$ and $(c,d)$ respectively. We have:
	\begin{align*}
		g_\WP(\nabla\tau_\alpha,\nabla\tau_{\alpha'}) = & g_\WP\bigg(\frac{\lambda_\mathbf{H}^{-2}}{2}\Big(\bar{\Theta k(t,u,a,c)}+\bar{\Theta k(t,u,b,d)}\Big),\frac{\lambda_\mathbf{H}^{-2}}{2}\Big(\bar{\Theta k(v,w,c,r)}+\bar{\Theta k(v,w,d,s)}\Big)\bigg) \\
		= & \frac{1}{16\pi}\bigg(T(\alpha,\alpha') + 2\sum_{n\in\mathbf{Z}}\bigg(\log\big|[u:t:B_1^n\gamma_0v:B_1^n\gamma_0w]\big| - \log\big|[u:t:B_2^nv:B_2^nw]|\bigg)\bigg).
	\end{align*}
	We have:
	\[
		\sum_{n\in\mathbf{Z}}\log\big|[u:t:B_2^nv:B_2^nw]\big| = D_2(\alpha,\alpha',\alpha),
	\]
	and because of the orientations of the curves:
	\[
		\sum_{n\in\mathbf{Z}}\log\big|[u:t:B_1^n\gamma_0v:B_1^n\gamma_0w]\big| = -D_1(\alpha^{-1},\alpha',\alpha).
	\]
	\\
	\ref{S4:Theo:TwistTwistPairing:Item4} We have:
	\begin{align*}
		g_\WP(\nabla\tau_\alpha,\nabla\tau_\alpha) = & g_\WP\bigg(\frac{\lambda_\mathbf{H}^{-2}}{2}\bar{\Theta k(t,u,a,c)},\frac{\lambda_\mathbf{H}^{-2}}{2}\bar{\Theta k(t,u,a,c)}\bigg) + g_\WP\bigg(\frac{\lambda_\mathbf{H}^{-2}}{2}\bar{\Theta k(t,u,b,d)},\frac{\lambda_\mathbf{H}^{-2}}{2}\bar{\Theta k(t,u,b,d)}\bigg) \\
		& + 2g_\WP\bigg(\frac{\lambda_\mathbf{H}^{-2}}{2}\bar{\Theta k(t,u,a,c)},\frac{\lambda_\mathbf{H}^{-2}}{2}\bar{\Theta k(t,u,b,d)}\bigg).
	\end{align*}
	Let $A,B_1,B_2\in\Gamma_0$ be the hyperbolic translations of axes $(t,u),(a,b),(c,d)$ respectively of length $\ell_\alpha,\ell_{\beta_1},\ell_{\beta_2}$. We have:
	\begin{align}
		\label{S4:Theo:TwistGradNorm:Demo1}g_\WP\bigg(\frac{\lambda_\mathbf{H}^{-2}}{2}\bar{\Theta k(t,u,a,c)},\frac{\lambda_\mathbf{H}^{-2}}{2}\bar{\Theta k(t,u,a,c)}\bigg) = & \frac{1}{2}\iint_\mathbf{H}y^2|k(t,u,a,c)(z)|^2\d x\d y \\
		\label{S4:Theo:TwistGradNorm:Demo2} & + \frac{1}{2}\sum_{n\neq0}\Re\iint_\mathbf{H}y^2\bar{k(t,u,a,c)(z)}k(t,u,A^na,A^nc)(z)\d x\d y \\
		\label{S4:Theo:TwistGradNorm:Demo3} & + \frac{1}{2}\sum_{n\neq0}\Re\iint_\mathbf{H}y^2\bar{k(t,u,a,c)(z)}k(B_1^nt,B_1^nu,a,B_1^nc)(z)\d x\d y \\
		\label{S4:Theo:TwistGradNorm:Demo4} & + \frac{1}{2}\sum_{n\neq0}\Re\iint_\mathbf{H}y^2\bar{k(t,u,a,c)(z)}k(B_2^nt,B_2^nu,B_2^na,c)(z)\d x\d y \\
		\label{S4:Theo:TwistGradNorm:Demo5} & + \frac{1}{2}\sum_\gamma\Re\iint_\mathbf{H}y^2\bar{k(t,u,a,c)(z)}k(\gamma t,\gamma u,\gamma a,\gamma c)\d x\d y,
	\end{align}
	where the last sum ranges over $\gamma\notin\langle A\rangle\cup\langle B_1\rangle\cup\langle B_2\rangle$. First, the sum (\ref{S4:Theo:TwistGradNorm:Demo5}) contributes to:
	\begin{equation}\label{S4:Theo:TwistGradNorm:Demo6}
		\frac{1}{16\pi}\sum_{\varepsilon,\varepsilon'}\varepsilon\varepsilon'\bigg(\sum_{c_{11}}R(\cosh\ell_{c_{11}})+\sum_{c_{22}}R(\cosh\ell_{c_{22}})-\sum_{c_{12}}R(\cosh\ell_{c_{12}})-\sum_{c_{21}}R(\cosh\ell_{c_{21}})\bigg),
	\end{equation}
	where $c_{ij}\in C(\sigma(\beta_i,\alpha^{\varepsilon}),\sigma(\beta_j,\alpha^{\varepsilon'}))$. The missing terms of (\ref{S4:Theo:TwistGradNorm:Demo6}) will be provided by (\ref{S4:Theo:TwistGradNorm:Demo1}), (\ref{S4:Theo:TwistGradNorm:Demo2}), (\ref{S4:Theo:TwistGradNorm:Demo3}) and (\ref{S4:Theo:TwistGradNorm:Demo4}). Next we have:
	\begin{align*}
		\frac{1}{2}\iint_\mathbf{H}y^2|k(t,u,a,c)(z)|^2\d x\d y = \frac{1}{16\pi}\bigg( & 8 - 2\log\big|[t:a:c:u]\big| - 2\log\big|[t:c:a:u]\big| \\
		& + 2S([t:u:a:c]) + 2S([t:u:c:a])\bigg).
	\end{align*}
	In this expression, one of the $S([t:u:a:c])$ contributes to the sum over $c_{12}\in C(\sigma(\beta_1,\alpha),\sigma(\beta_2,\alpha^{-1}))$ of (\ref{S4:Theo:TwistGradNorm:Demo6}), the other contributes to the sum over $c_{21}\in C(\sigma(\beta_2,\alpha^{-1}),\sigma(\beta_1,\alpha))$. We do the same for the term $2S([t:u:c:a])$. We also have:
	\[
		[t:u:a:c] = -\sinh^2\Big(\frac{\delta}{2}\Big),
	\]
	hence:
	\[
		- 2\log\big|[t:a:c:u]\big| - 2\log\big|[t:c:a:u]\big| = -4\log\sinh\Big(\frac{\delta}{2}\Big) + 8\log\cosh\Big(\frac{\delta}{2}\Big).
	\]
	Let us now focus on the sums (\ref{S4:Theo:TwistGradNorm:Demo3}) and (\ref{S4:Theo:TwistGradNorm:Demo4}). The sum (\ref{S4:Theo:TwistGradNorm:Demo3}) equals:
	\begin{align}
		\label{S4:Theo:TwistGradNorm:Demo7} & \frac{1}{16\pi}\sum_{n\neq0}\log\big|[u:t:B_1^nt:B_1^nu]\big| \\
		\label{S4:Theo:TwistGradNorm:Demo8} & + \frac{1}{16\pi}\sum_{n\neq0}\bigg(\begin{aligned}[t]
			& S([B_1^nt:t:c:B_1^nc]) - S([B_1^nt:t:a:B_1^nc]) - S([B_1^nt:u:c:B_1^nc]) \\
			& + S([B_1^nt:u:a:B_1^nc]) - S([B_1^nt:t:c:a]) + S([B_1^nt:u:c:a]) \\
			& - S([B_1^nu:t:c:B_1^nc]) + S([B_1^nu:t:a:B_1^nc]) + S([B_1^nu:u:c:B_1^nc]) \\
			& - S([B_1^nu:u:a:B_1^nc]) + S([B_1^nu:t:c:a]) - S([B_1^nu:u:c:a])\bigg)
		\end{aligned}
	\end{align}
	The sum (\ref{S4:Theo:TwistGradNorm:Demo8}) contributes to (\ref{S4:Theo:TwistGradNorm:Demo6}). Since $(a,b)$ is to the left of both $(t,u)$ and $B_1^n\cdot(t,u)$, we have:
	\[
		\sum_{n\neq0}\log\big|[u:t:B_1^nt:B_1^nu]\big| = -D_1(\alpha,\alpha,\beta_1).
	\]
	We similarly split the sum (\ref{S4:Theo:TwistGradNorm:Demo4}) into $-D_1(\alpha,\alpha,\beta_2)$ and a contribution to (\ref{S4:Theo:TwistGradNorm:Demo6}). Finally, the sum (\ref{S4:Theo:TwistGradNorm:Demo2}) equals:
	\begin{align}
		\label{S4:Theo:TwistGradNorm:Demo9} & \frac{1}{8\pi}\sum_{n\neq0}\log\big|[c:a:A^na:A^nc]\big| \\
		\label{S4:Theo:TwistGradNorm:Demo10} & + \frac{1}{16\pi}\sum_{n\neq0}\bigg(\begin{aligned}[t]
			& - S([A^na:a:u:t]) + S([A^na:c:u:t]) - S([A^na:a:t:u]) \\
			& + S([A^na:c:t:u]) + S([A^nc:a:u:t]) - S([A^nc:c:u:t]) \\
			& + S([A^nc:a:t:u]) - S([A^nc:c:t:u])\bigg).
		\end{aligned}
	\end{align}
	The sum (\ref{S4:Theo:TwistGradNorm:Demo10}) gives the missing part of (\ref{S4:Theo:TwistGradNorm:Demo6}), and we have:
	\[
		[c:a:A^na:A^nc] = \frac{r_n}{r_n-1},
	\]
	with:
	\[
		r_n = [a:A^na:A^nc:c] = \frac{[t:a:u:A^nc]\cdot[t:A^na:u:c]}{[t:u:A^na:A^nc]\cdot[t:u:a:c]} = \bigg(\frac{\cosh(\frac{\delta_n}{2})\cosh(\frac{\delta_{-n}}{2})}{\cosh^2(\frac{\delta}{2})}\bigg)^2.
	\]
	It follows:
	\[
		\sum_{n\neq0}\log\big|[c:a:A^na:A^nc]\big| = \sum_{n\neq0}\rho\bigg(\frac{\cosh^2(\frac{\delta}{2})}{\cosh(\frac{\delta_n}{2})\cosh(\frac{\delta_{-n}}{2})}\bigg).
	\]
	Repeating this for $2g_\WP(\frac{\lambda_\mathbf{H}^{-2}}{2}\bar{\Theta k(t,u,a,c)},\frac{\lambda_\mathbf{H}^{-2}}{2}\bar{\Theta k(t,u,b,d)})$ and $g_\WP(\frac{\lambda_\mathbf{H}^{-2}}{2}\bar{\Theta k(t,u,b,d)},\frac{\lambda_\mathbf{H}^{-2}}{2}\bar{\Theta k(t,u,b,d)})$ yields the conclusion.\\
	\ref{S4:Theo:TwistTwistPairing:Item5} The difference here with the previous case is that there exist $\gamma_1,\gamma_2,\gamma_0=\gamma_1\gamma_2^{-1}\in\Gamma_0$ such that $\gamma_1\cdot(t,u)=(a,b),\gamma_2\cdot(t,u)=(c,d)$ and $\gamma_0\cdot(c,d)=(a,b)$. Thus in addition to the case of $\alpha$ neither self-neighbor nor self-coneighbor, the pairing $g_\WP(\frac{\lambda_\mathbf{H}^{-2}}{2}\bar{\Theta k(t,u,a,c)},\frac{\lambda_\mathbf{H}^{-2}}{2}\bar{\Theta k(t,u,a,c)})$ brings the new following terms:
	\begin{equation}\label{S4:Theo:TwistGradNorm:Demo11}
		\begin{aligned}
			\frac{1}{16\pi}\sum_{n\in\mathbf{Z}}\bigg( & \log\big|[u:t:B_1^n\gamma_1 a:B_1^n\gamma_1 c]\big|+\log\big|[c:a:A^n\gamma_1^{-1} t:A^n\gamma_1^{-1}u]\big| \\
			& - \log\big|[u:t:B_2^n\gamma_2a:B_2^n\gamma^nc]\big|-\log\big|[c:a:A^n\gamma_2^{-1}t:A^n\gamma_2^{-1}u]\big| \\
			& - \log\big|[u:t:B_1^n\gamma_0 t:B_1^n\gamma_0 u]\big|-\log\big|[u:t:B_2^n\gamma_0^{-1}t:B_2^n\gamma_0^{-1}u]\big|\bigg).
		\end{aligned}
	\end{equation}
	Since $\gamma_1\cdot(t,u)=(a,b)$, we have $\gamma_1\langle A\rangle = \langle B_1\rangle\gamma_1$. We similarly have $\gamma_2\langle A\rangle=\langle B_2\rangle\gamma_2$ and $\langle B_1\rangle\gamma_0=\gamma_0\langle B_2\rangle$. Hence (\ref{S4:Theo:TwistGradNorm:Demo11}) equals:
	\[
		\frac{1}{8\pi}\sum_{n\in\mathbf{Z}}\bigg(\log\big|[u:t:B_1^n\gamma_1 a:B_1^n\gamma_1 c]\big|- \log\big|[u:t:B_2^n\gamma_2a:B_2^n\gamma^nc]\big|- \log\big|[u:t:B_1^n\gamma_0 t:B_1^n\gamma_0 u]\big|\bigg).
	\]
	Repeating the same for the other pairings, the total contribution we add to the case neither self-neighbor nor self-coneighbor is:
	\[
		-\frac{1}{4\pi}\sum_{n\in\mathbf{Z}}\log\big|[u:t:B_1^n\gamma_0t:B_1^n\gamma_0u]\big|=-\frac{1}{4\pi}D_2(\alpha,\alpha^{-1},\alpha).
	\]
\end{proof}

\begin{Rem}
	As we noticed in the proof of \ref{S4:Theo:TwistTwistPairing:Item1}, since in Figure \ref{AppA:Fig:NeiNonConei:SubfigB}, the geodesics $\sigma(\beta_2^{\varepsilon_1},\alpha^\varepsilon)$ and $\sigma(\beta_1{\prime\varepsilon_2},\alpha^{\prime\varepsilon'})$ are contained in the same pair of pants, the regular part $T(\alpha,\alpha')$ will contain an angular contribution, which is not the case for curves that are neither neighbors nor coneighbors.
\end{Rem}

\subsection{The almost complex structure of the Teichmüller space}

Let us denote by $J\colon T\mathcal{T}_g\longrightarrow T\mathcal{T}_g$ the almost complex structure of $\mathcal{T}_g$. Since $(g_\WP,\omega_\WP,J)$ is a compatible triple i.e. since we have the relation:
\begin{equation}\label{S4:Eq:CompTriple}
	\forall x,y\in T\mathcal{T}_g, g_\WP(x,y) = \omega_\WP(x,Jy),
\end{equation}
the knowledge of the expressions of $g_\WP$ and $\omega_\WP$ in Fenchel-Nielsen coordinates enables us to obtain the one of $J$. Indeed, let $\mathscr{P}$ be a pants decomposition of $S_0$, from (\ref{S4:Eq:CompTriple}) we deduce:
\begin{align*}
	J\Big(\frac{\partial}{\partial\ell_\alpha}\Big) = & \sum_{\beta\in\mathscr{P}}\bigg(g_\WP(\nabla\tau_\alpha,\nabla\ell_\beta)\frac{\partial}{\partial\ell_\beta}+g_\WP(\nabla\tau_\alpha,\nabla\tau_\beta)\frac{\partial}{\partial\tau_\beta}\bigg) \\
	J\Big(\frac{\partial}{\partial\tau_\alpha}\Big) = & -\sum_{\beta\in\mathscr{P}}\bigg(g_\WP(\nabla\ell_\alpha,\nabla\ell_\beta)\frac{\partial}{\partial\ell_\beta}+g_\WP(\nabla\ell_\alpha,\nabla\tau_\beta)\frac{\partial}{\partial\tau_\beta}\bigg).
\end{align*}
Let $\alpha,\alpha'\in\mathscr{P}$, denote:
\[
	Q(\alpha,\alpha') = 16\pi g_\WP(\nabla\tau_\alpha,\nabla\tau_{\alpha'})-T(\alpha,\alpha').
\]
Using our computations on the pairings $g_\WP(\nabla\tau_\alpha,\nabla\ell_\beta)$ and the results of Riera for the pairings $g_\WP(\nabla\ell_\alpha,\nabla\ell_\beta)$ from \cite{Rie05}, we obtain the following:

\begin{Theo}
	Let $\mathscr{P}$ be a pants decomposition of $S_0$. For each $\alpha\in\mathscr{P}$, denote by $\beta_1(\alpha)$ and $\beta_2(\alpha)$ the curves in $\mathscr{P}$ used to determine the twist $\tau_\alpha$, with $\beta_1(\alpha)$ to the left of $\alpha$ and $\beta_2(\alpha)$ to the right.
	\begin{align*}
		J\Big(\frac{\partial}{\partial\tau_\alpha}\Big) = -\frac{2\ell_\alpha}{\pi}\frac{\partial}{\partial\ell_\alpha}-\frac{\tau_\alpha}{2\pi}\frac{\partial}{\partial\tau_\alpha} - \frac{1}{4\pi}\sum_{\beta\in\mathscr{P}}\bigg[ & 8\bigg(\sum_{c\in C(\alpha,\beta)}R(\cosh\ell_c)\bigg)\frac{\partial}{\partial\ell_\beta} \\
		& -\bigg(\sum_{\varepsilon,\varepsilon'}\varepsilon\bigg(\sum_{c_1}R(\cosh\ell_{c_1})-\sum_{c_2}R(\cosh\ell_{c_2})\bigg)\bigg)\frac{\partial}{\partial\tau_\beta}\bigg],
	\end{align*}
	where the sums range over $\varepsilon,\varepsilon'\in\{-1,1\}$, $c_1\in C(\alpha,\sigma(\beta^\varepsilon,\beta_1(\beta)^{\varepsilon'}))$ and $c_2\in C(\alpha,\sigma(\beta^\varepsilon,\beta_2(\beta)^{\varepsilon'}))$.
	
	We also have:
	\begin{align*}
		J\Big(\frac{\partial}{\partial\ell_\alpha}\Big) = \frac{\tau_\alpha}{2\pi}\frac{\partial}{\partial\ell_\alpha} + \frac{1}{16\pi}\sum_{\beta\in\mathscr{P}}\bigg[ & \big(T(\alpha,\beta)+Q(\alpha,\beta)\big)\frac{\partial}{\partial\tau_\beta} \\
		& -4\bigg(\sum_{\varepsilon,\varepsilon'}\varepsilon\bigg(\sum_{c_1}R(\cosh\ell_{c_1})-\sum_{c_2}R(\cosh\ell_{c_2})\bigg)\bigg)\frac{\partial}{\partial\ell_\beta}\bigg].
	\end{align*}
\end{Theo}

\appendix

\section{The possible configurations of neighbor or coneighbor curves}\label{AppA}

\begin{figure}[H]
	\centering
	\begin{subfigure}[c]{.49\textwidth}
		\centering
		\includegraphics[page=1,width=.75\textwidth]{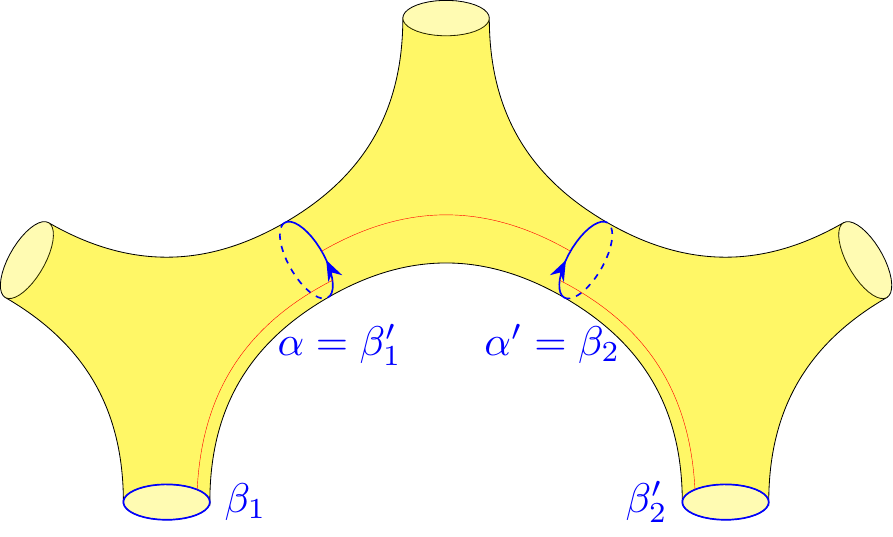}
		\caption{}
		\label{AppA:Fig:NeiNonConei:SubfigA}
	\end{subfigure}
	\hfill
	\begin{subfigure}[c]{.49\textwidth}
		\centering
		\includegraphics[page=3,width=.75\textwidth]{FiguresCurves}
		\caption{}
		\label{AppA:Fig:NeiNonConei:SubfigB}
	\end{subfigure}
	\\
	\begin{subfigure}[c]{.49\textwidth}
		\centering
		\includegraphics[page=13,width=.75\textwidth]{FiguresCurves}
		\caption{}
		\label{AppA:Fig:NeiNonConei:SubfigC}
	\end{subfigure}
	\hfill
	\begin{subfigure}[c]{.49\textwidth}
		\centering
		\includegraphics[page=14,width=.75\textwidth]{FiguresCurves}
		\caption{}
		\label{AppA:Fig:NeiNonConei:SubfigD}
	\end{subfigure}
	\\
	\begin{subfigure}[c]{.49\textwidth}
		\centering
		\includegraphics[page=15,width=.75\textwidth]{FiguresCurves}
		\caption{}
		\label{AppA:Fig:NeiNonConei:SubfigE}
	\end{subfigure}
	\hfill
	\begin{subfigure}[c]{.49\textwidth}
		\centering
		\includegraphics[page=16,width=.75\textwidth]{FiguresCurves}
		\caption{}
		\label{AppA:Fig:NeiNonConei:SubfigF}
	\end{subfigure}
	\caption{All possible configurations of curves $\alpha$ and $\alpha'$ that are neighbors and not coneighbors (common perpendiculars used to define the twists are displayed in red).}
	\label{AppA:Fig:NeiNonConei}
\end{figure}

We enumerate in this appendix all the possible configurations of pairs of distinct curves that are neighbors, coneighbors or both. Since modifying the orientation of the curve $\alpha$ results in a multiplication by $-1$ of $\tau_\alpha$, we only represent one orientation of curves for each case. It is also to be noticed that in several cases we do not take into acount the possibility that one of the two curves is a self-neighbor or a self-coneighbor (e.g. in Figure \ref{AppA:Fig:NeiNonConei:SubfigB}, where we do not display the case of $\alpha'$ self-coneighbor, i.e. the case where we have $\beta_1'=\beta_2'$ in addition to the equality of Figure \ref{AppA:Fig:NeiNonConei:SubfigB}). The reason for that is that in the cases where we do not distinguish self-neighboring or self-coneighboring curves from non self-neighboring ones or non self-coneighboring ones, the fact that one of the curves is a self-neighbor or a self-coneighbor does not impact the neighboring relations between \emph{the two} curves $\alpha$ and $\alpha'$. Thus, in these cases, the fact that one of the curves is a self-neighbor or a self-coneighbor does not impact the computation of the pairing $g_\WP(\nabla\tau_\alpha,\nabla\tau_{\alpha'})$.

However, the fact that $\alpha$ is a self-neighbor or self-coneighbor has an impact on the computation of the square norm $g_\WP(\nabla\tau_\alpha,\nabla\tau_\alpha)$.

\begin{figure}[H]
	\centering
	\begin{subfigure}[c]{.49\textwidth}
		\centering
		\includegraphics[page=2,width=.75\textwidth]{FiguresCurves}
		\caption{}
		\label{AppA:Fig:NeiConei:SubfigA}
	\end{subfigure}
	\hfill
	\begin{subfigure}[c]{.49\textwidth}
		\centering
		\includegraphics[page=4,width=.75\textwidth]{FiguresCurves}
		\caption{}
		\label{AppA:Fig:NeiConei:SubfigB}
	\end{subfigure}
	\\
	\begin{subfigure}[c]{.49\textwidth}
		\centering
		\includegraphics[page=5,width=.75\textwidth]{FiguresCurves}
		\caption{}
		\label{AppA:Fig:NeiConei:SubfigC}
	\end{subfigure}
	\hfill
	\begin{subfigure}[c]{.49\textwidth}
		\centering
		\includegraphics[page=17,width=.75\textwidth]{FiguresCurves}
		\caption{}
		\label{AppA:Fig:NeiConei:SubfigD}
	\end{subfigure}
	\\
	\begin{subfigure}[c]{.49\textwidth}
		\centering
		\includegraphics[page=18,width=.75\textwidth]{FiguresCurves}
		\caption{}
		\label{AppA:Fig:NeiConei:SubfigE}
	\end{subfigure}
	\hfill
	\begin{subfigure}[c]{.49\textwidth}
		\centering
		\includegraphics[page=21,width=.75\textwidth]{FiguresCurves}
		\caption{}
		\label{AppA:Fig:NeiConei:SubfigF}
	\end{subfigure}
	\\
	\begin{subfigure}[c]{.49\textwidth}
		\centering
		\includegraphics[page=19,width=.75\textwidth]{FiguresCurves}
		\caption{}
		\label{AppA:Fig:NeiConei:SubfigG}
	\end{subfigure}
	\hfill
	\begin{subfigure}[c]{.49\textwidth}
		\centering
		\includegraphics[page=20,width=.75\textwidth]{FiguresCurves}
		\caption{}
		\label{AppA:Fig:NeiConei:SubfigH}
	\end{subfigure}
	\caption{All possible configurations of curves $\alpha$ and $\alpha'$ that are neighbors and coneighbors.}
	\label{AppA:Fig:NeiConei}
\end{figure}

\begin{figure}[H]
	\centering
	\begin{subfigure}[c]{.49\textwidth}
		\centering
		\includegraphics[page=6,width=.75\textwidth]{FiguresCurves}
		\caption{}
		\label{AppA:Fig:NonNeiConei:SubfigA}
	\end{subfigure}
	\hfill
	\begin{subfigure}[c]{.49\textwidth}
		\centering
		\includegraphics[page=7,width=.75\textwidth]{FiguresCurves}
		\caption{}
		\label{AppA:Fig:NonNeiConei:SubfigB}
	\end{subfigure}
	\\
	\begin{subfigure}[c]{.49\textwidth}
		\centering
		\includegraphics[page=8,width=.75\textwidth]{FiguresCurves}
		\caption{}
		\label{AppA:Fig:NonNeiConei:SubfigC}
	\end{subfigure}
	\hfill
	\begin{subfigure}[c]{.49\textwidth}
		\centering
		\includegraphics[page=9,width=.75\textwidth]{FiguresCurves}
		\caption{}
		\label{AppA:Fig:NonNeiConei:SubfigD}
	\end{subfigure}
	\\
	\begin{subfigure}{.49\textwidth}
		\centering
		\includegraphics[page=10,width=.75\textwidth]{FiguresCurves}
		\caption{}
		\label{AppA:Fig:NonNeiConei:SubfigE}
	\end{subfigure}
	\hfill
	\begin{subfigure}{.49\textwidth}
		\centering
		\includegraphics[page=11,width=.75\textwidth]{FiguresCurves}
		\caption{}
		\label{AppA:Fig:NonNeiConei:SubfigF}
	\end{subfigure}
	\\
	\begin{subfigure}{.49\textwidth}
		\centering
		\includegraphics[page=12,width=.75\textwidth]{FiguresCurves}
		\caption{}
		\label{AppA:Fig:NonNeiConei:SubfigG}
	\end{subfigure}
	\caption{All possible configurations of curves $\alpha$ and $\alpha'$ that are coneighbors and not neighbors.}
	\label{AppA:Fig:NonNeiConei}
\end{figure}

\printbibliography

\end{document}